\documentclass{amsart}
\usepackage{amssymb,amsmath,amsthm,mathrsfs}
\usepackage[fleqn,tbtags]{mathtools}
\usepackage[shortlabels]{enumitem}
\usepackage{graphicx,tikz,flafter}
\usetikzlibrary{arrows.meta,calc}
\usepackage[pdfusetitle,colorlinks,linkcolor=blue,citecolor=blue,urlcolor=red]{hyperref}

\let\le\leqslant \let\leq\leqslant
\let\ge\geqslant \let\geq\geqslant

\theoremstyle{plain}
\newtheorem{theorem}{Theorem}[section]
\newtheorem{proposition}[theorem]{Proposition}
\newtheorem{lemma}[theorem]{Lemma}
\newtheorem{corollary}[theorem]{Corollary}
\theoremstyle{remark}
\newtheorem{remark}[theorem]{Remark}
\numberwithin{equation}{section}
\newcommand{\C}{\mathbb C}
\newcommand{\N}{\mathbb N}
\newcommand{\R}{\mathbb R}
\newcommand{\E}{\mathbb E}
\newcommand{\cL}{\mathscr L}
\newcommand{\dd}{\,\mathrm d}
\newcommand{\dom}{\mathsf{D}}

\title[Optimal angle of dimension-free OU analyticity]{On the optimal angle of dimension-free analyticity for vector-valued Ornstein--Uhlenbeck semigroups}

\author{Jan van Neerven}

\date{\today}



\begin{document}
\begin{abstract}
Let \(1<p,q<\infty\) and put \(\theta_r=\arccos|1-2/r|\) for \(1<r<\infty\). We prove that the optimal angle of dimension-free bounded holomorphy for the classical Ornstein--Uhlenbeck semigroup on \(L^p(\mathbb R^d,\gamma_d;L^q(0,1))\) is \(\min\{\theta_p,\theta_q\}\). The semigroup is contractive on this sector. More generally, we characterise all complex times in the right half-plane at which the operator norms are bounded uniformly in \(d\). At each such time the operator norm is one in every dimension.

In each \emph{fixed} dimension \(d\geq1\), the optimal angle of bounded holomorphy on \(L^p(\mathbb R^d,\gamma_d;X)\) equals \(\theta_p\) for every nonzero Banach space \(X\). If \(X\) is infinite-dimensional and \(K\)-convex, with type and cotype indices \(p_X\) and \(q_X\), its dimension-free angle is at most \(\min\{\theta_p,\theta_{p_X},\theta_{q_X}\}\). On the countable Gaussian product, the \(H^\infty\)-calculus angle of the positive generator with coefficients in \(L^q(0,1)\) equals \(\pi/2-\min\{\theta_p,\theta_q\}\). At every smaller positive angle we obtain an exponential lower bound in \(d\) for the finite-dimensional calculus constants, allowing the value \(+\infty\).
\end{abstract}

\maketitle

\section{Introduction}

Let \(\gamma_d\) be the standard Gaussian measure on \(\R^d\), given in terms of its density by
\[\dd \gamma_d(x) = \frac1{(2\pi)^{d/2}}\exp(-|x|^2/2)\dd x.\]
For \(1<p<\infty\), the Ornstein--Uhlenbeck semigroup on \(L^p(\R^d,\gamma_d)\) is given by Mehler's formula
\begin{equation}\label{eq:Mehler-intro}
 P_d(t)f(x)=\int_{\R^d}
 f\bigl(e^{-t}x+\sqrt{1-e^{-2t}}\,y\bigr)\dd\gamma_d(y),
 \qquad t\geq0.
\end{equation}
It is a strongly continuous semigroup of positive contractions and admits a contractive holomorphic extension to the open sector
\begin{equation}\label{eq:theta-p}
 \Sigma_{\theta_p}=\bigl\{z\in\C\setminus\{0\}:\, |\arg z|<\theta_p\bigr\}, \qquad \theta_p=\arccos\Bigl|1-\frac2p\Bigr|,
\end{equation}
where the argument is taken in the open interval \((-\pi,\pi)\). The angle \(\theta_p\) is optimal already in dimension one, as follows from the complex hypercontractivity results of Weissler~\cite{Weissler1979} and Epperson~\cite{Epperson1989}. The same upper bound holds in every dimension by restriction to functions of the first coordinate. See also \cite{Harris2019,Janson1997,vanNeervenPortal2018}.

Now let \(X\) be a complex Banach space. Since \(P_d(t)\) is a positive contraction, \cite[Theorem~2.1.3]{HNVW1} gives a unique contraction \(P_d^X(t)\) on \(L^p(\R^d,\gamma_d;X)\) satisfying
\[
 P_d^X(t)(f\otimes x)=(P_d(t)f)\otimes x,
 \qquad f\in L^p(\R^d,\gamma_d),\quad x\in X.
\]
Here \((f\otimes x)(u)=f(u)x\). The semigroup law follows from the scalar one on finite sums of such tensors and then on all of \(L^p(\R^d,\gamma_d;X)\) by density. On these finite sums strong continuity at zero follows from scalar strong continuity. Since the operators are contractions, approximation by finite sums gives strong continuity for every \(F\in L^p(\R^d,\gamma_d;X)\).

\subsection{Holomorphy in fixed dimension}

Suppose first that \(d\geq1\) is fixed. In Theorem~\ref{thm:fixed-dimensional-sectoriality} it is shown that for every Banach space \(X\) the semigroup \(P_d^X\) extends holomorphically to the sector \(\Sigma_{\theta_p}\) and satisfies the estimate
\begin{equation}\label{eq:intro-fixed-dimensional-bound}
 \sup_{z\in\Sigma_\vartheta}
 \|P_d^X(z)\|_{\cL(L^p(\R^d,\gamma_d;X))}
 \leq\Bigl(\frac{2}{\cos\vartheta-|1-2/p|}\Bigr)^{d/2},
 \qquad 0<\vartheta<\theta_p.
\end{equation}
The proof proceeds by representing the operators \(P_d^X(z)\) as integral operators with respect to the Mehler kernel. If \(T\) is an integral operator with scalar kernel \(k\) relative to a measure \(\mu\) on \(\R^d\), then
\[
 \|TF(x)\|_X\leq\int_{\R^d}|k(x,y)|\,\|F(y)\|_X\dd\mu(y).
\]
It therefore suffices to estimate a scalar integral operator. Using this idea, \eqref{eq:intro-fixed-dimensional-bound} is obtained by refining Harris's estimate for the Mehler kernel~\cite{Harris2019}. Note that the estimate \eqref{eq:intro-fixed-dimensional-bound} is independent of the space \(X\).

If \(X\ne\{0\}\), the angle \(\theta_p\) is optimal. Indeed, for a unit vector \(x_0\in X\), the map \(f\mapsto f\otimes x_0\) identifies \(L^p(\R^d,\gamma_d)\) isometrically with a closed subspace on which \(P_d^X(t)\) acts as \(P_d(t)\). By uniqueness of holomorphic continuation, a bounded extension to a larger sector would give a bounded scalar extension to the same sector.

Corollary~\ref{cor:fixed-full-sector} determines when \(P_d^X\) is uniformly bounded on the full sector \(\Sigma_{\theta_p}\) in fixed dimension \(d\). If \(p\ne2\), we obtain a bound depending only on \(p\) and \(d\). If \(p=2\), the semigroup is uniformly bounded on the right half-plane if and only if \(X\) is isomorphic to a Hilbert space; in this case the bound may depend on \(X\) and can be chosen independently of \(d\).

\subsection{Dimension-free holomorphy}

The bound in \eqref{eq:intro-fixed-dimensional-bound} grows exponentially with \(d\). To ask for an angle on which the norms can be bounded independently of \(d\), we put
\begin{equation}\label{eq:def-Theta-pX}
 \Theta_p(X):=\sup\Bigl\{\theta\in(0,\pi/2]:
  \sup_{d\geq1}\sup_{z\in\Sigma_\theta}\|P_d^X(z)\|_{\mathscr L(L^p(\R^d,\gamma_d;X))}<\infty\Bigr\},
\end{equation}
with supremum zero when the set is empty. By Pisier's theorem~\cite{Pisier1982} (see also \cite{HNVW2}) we have
\[\Theta_p(X)>0 \ \Longleftrightarrow \  X \hbox{ is }K\hbox{-convex}.\]  Related questions concerning the preservation of analyticity under tensorisation are considered in \cite{Arhancet2015}.

This raises two questions. Are the operators \(P_d^X(z)\) bounded uniformly in \(d\) and \(z\in\Sigma_{\theta_p}\) for every Banach space \(X\)? If \(X\) is \(K\)-convex, do we have \(\Theta_p(X) = \theta_p\)?

\subsection{Mixed norms and Gaussian sharpness}

For \(X=L^q(0,1)\) the dimension-free angle can be computed explicitly. Writing \(\theta_q\) for the angle in \eqref{eq:theta-p} with \(q\) in place of \(p\), in Theorem~\ref{thm:mixed-optimal-angle} we obtain that for all \(1<p,q<\infty\),
\begin{equation}\label{eq:intro-mixed-exact}
 \Theta_p(L^q(0,1))=\min\{\theta_p,\theta_q\}.
\end{equation}
More precisely, put \(\theta_{p,q}=\min\{\theta_p,\theta_q\}\). We show that for every \(d\geq1\) the semigroup \((P_d^{L^q(0,1)}(t))_{t\geq 0}\) on \(L^p(\R^d,\gamma_d;L^q(0,1))\) extends to a holomorphic semigroup of contractions on \(\Sigma_{\theta_{p,q}}\). Proposition~\ref{prop:mixed-sector-contractivity} proves this contractivity assertion for \(L^q(S,\nu)\) over any measure space \((S,\nu)\).

When \(q=p\), the angle for \(L^p(0,1)\)-valued functions can also be read off from the scalar Ornstein--Uhlenbeck semigroup. To see this, let \(F\) be a polynomial in \(x\in\R^d\) with coefficients in \(L^p(0,1)\), and write \(F_s(x)=F(x)(s)\) for almost every \(s\in(0,1)\). Since \(P_d(z)\) acts only on the variable \(x\), Fubini's theorem gives
\[
 \|P_d^{L^p(0,1)}(z)F\|_{L^p(\R^d,\gamma_d;L^p(0,1))}^{p}
 =\int_0^1\|P_d(z)F_s\|_{L^p(\R^d,\gamma_d)}^{p}\dd s.
\]
Applying the scalar operator norm bound under the integral and using polynomial density gives the same bound on the space of \(L^p(0,1)\)-valued functions. Conversely, taking \(F(x)(s)=f(x)\) recovers the scalar norm. Thus the two operator norms agree in every dimension, and \(\Theta_p(L^p(0,1))=\theta_p\).

For \(L^q(0,1)\), the following lower bound explains the optimality in \eqref{eq:intro-mixed-exact}. If \(\min\{\theta_p,\theta_q\}<\theta\leq\pi/2\), there are a point \(z\in\Sigma_\theta\) and a constant \(c>1\) such that
\[
 \|P_d^{L^q(0,1)}(z)\|\geq c^d,\qquad d\geq1.
\]
The same time \(z\) works for every \(d\), so the norms on any larger sector cannot be bounded independently of the dimension.

For a general symmetric contraction semigroup on a \(\sigma\)-finite measure space \((S,\nu)\), He \cite[Proposition~2.7]{He2026} proved that its coordinatewise extension to \(L^p(S,\nu;\ell^q)\) is contractive on \(\Sigma_{\theta_{p,q}}\). He showed that a single direct sum of generators on finite Hamming cubes attains this angle for all \(1<p,q<\infty\) \cite[Theorem~3.1]{He2026}. In his construction, translations on each cube transfer the scalar obstruction at exponent \(q\) to \(\ell^q\)-valued functions. For the scalar estimates on the cube, He refers to Ivanisvili and Nazarov~\cite[Lemma~2.1 and Section~2.2]{IvanisviliNazarov2022}. An application of He's holomorphic multiplier theorem for symmetric contraction generators is presented in Section~\ref{sec:calculus-cost}.

Arhancet and Kriegler \cite[Theorem 7.1]{ArhancetKriegler2026} also obtain the sector \(\Sigma_{\theta_{p,q}}\) for symmetric contraction semigroups with coefficients in \(L^q(S,\nu)\), where \((S,\nu)\) is an arbitrary \(\sigma\)-finite measure space. They prove sharpness by means of the Walsh semigroups on finite cubes. If a complex Banach space \(X\) contains copies of \(\ell_n^q\) with distortion bounded independently of \(n\), their Corollary 7.2 shows that bounds on the rays of angles \(\pm\varphi\), uniform over all symmetric contraction semigroups on \(X\)-valued \(L^p\)-spaces, require \(\varphi\leq\theta_{p,q}\).

For each \(p\) one can choose \(q\) with \(\theta_q<\theta_p\). Thus even a UMD space such as \(L^q(0,1)\) can have a dimension-free angle strictly smaller than the optimal angle \(\theta_p\) in each fixed Gaussian dimension (Corollary~\ref{cor:negative-answer}).

\subsection{Type, cotype, and pointwise bounds}
The polynomials used to prove the lower bounds have coefficients in finite-dimensional spaces \(\ell_m^q\). By finite representability arguments, this leads to the result that if \(X\) is infinite-dimensional and \(K\)-convex, then
\begin{equation}\label{eq:intro-mixed-type-cotype}
 \Theta_p(X)\leq\min\{\theta_p,\theta_{p_X},\theta_{q_X}\},
\end{equation}
where \(p_X\) and \(q_X\) are the optimal type and cotype indices of \(X\). The Maurey--Pisier theorem~\cite[Theorem~2.3]{MaureyPisier1976} supplies real copies of the finite-dimensional \(\ell^{p_X}\)- and \(\ell^{q_X}\)-spaces in the underlying real space of \(X\). In Section~\ref{sec:sharp-geometry} we use independent random phases to pass from these real embeddings to estimates for the complex-time operators. No assumption that the endpoint type or cotype is attained is needed. The bound is attained when \(X=L^q(0,1)\).

For \(X=L^q(0,1)\) we can also determine precisely which individual complex times admit a bound independent of \(d\). Write \(z=t+i\tau\), and set \(\chi_r=|r-2|/(2\sqrt{r-1})\) for \(1<r<\infty\). By Theorem~\ref{thm:exact-complex-region} and \eqref{eq:exact-time-region}, the condition is
\[
 \sinh t\geq\max\{\chi_p,\chi_q\}\,|\sin\tau|.
\]
If it holds, the operator norm is one in every dimension, including at boundary points. At every other time the norms are at least \(c^d\), where \(c>1\) depends on \(p,q,z\). In the parameter \(w=e^{-z}\), this region is the intersection of the two scalar Mehler contractivity regions at exponents \(p\) and \(q\). For necessity we test affine polynomials with arbitrary complex coefficients. Sufficiency follows by applying the Gaussian hypercontractivity theorem of Ivanisvili and Kalantzopoulos \cite[Theorem~13]{IvanisviliKalantzopoulos2025} to the mixed norm.

\subsection{The functional calculus}

Combining the Gaussian angle formula with He's Theorem~A \cite{He2026} determines the optimal \(H^\infty\)-calculus angle of the positive Ornstein--Uhlenbeck generator \(A_{p,q}\) on \(L^p(\R^{\N},\gamma_\infty;L^q(0,1))\), where \(\gamma_\infty\) is the countable product of the standard Gaussian measures on \(\R\). Corollary~\ref{cor:exact-OU-calculus-angle} gives
\[
 \omega_{H^\infty}(A_{p,q})=\omega(A_{p,q})
 =\max\Bigl\{\arcsin\Bigl|1-\frac2p\Bigr|,
             \arcsin\Bigl|1-\frac2q\Bigr|\Bigr\}.
\]
The lower bound comes from the sectorial angle of the Gaussian generator, and He's theorem gives the matching upper bound. The equality of these two angles answers the stronger question in \cite[Problem~P.11]{HNVW2} for the classical Ornstein--Uhlenbeck semigroup with \(L^q(0,1)\)-valued functions. The related Problem~P.13 in the same volume asks whether the angles coincide for every sectorial operator on a scalar \(L^p\)-space that admits a bounded \(H^\infty\)-calculus. In finite Gaussian dimension we obtain an exponential lower bound for the calculus constants on every sector narrower than this limiting angle.

Section~\ref{sec:prelim} introduces the dimension-free framework, and Section~\ref{sec:fixed-dimensional-sectoriality} proves the fixed-dimensional estimate~\eqref{eq:intro-fixed-dimensional-bound}. The mixed-norm formula and its geometric consequences are proved in Sections~\ref{sec:mixed-optimal} and~\ref{sec:sharp-geometry}. Section~\ref{sec:forbidden} determines the full complex-time region for mixed norms and derives pointwise obstructions for other Banach spaces. Section~\ref{sec:calculus-cost} treats the functional calculus.

\section{The dimension-free angle}\label{sec:prelim}

We first make precise the complex-time action used in \eqref{eq:def-Theta-pX} and its relation to the semigroup on a countable Gaussian product. Throughout the paper, Banach spaces are complex and linear maps are complex-linear. Unless stated otherwise, \(1<p<\infty\). We refer to \cite{Janson1997,Nualart2006} for Gaussian Hilbert spaces and Wiener chaoses, to \cite{Bogachev1998} for Gaussian measures, and to \cite{HNVW1,Pisier2016} for Banach space geometry.

The Hermite decomposition diagonalises the Ornstein--Uhlenbeck semigroup:
\[
 L^2(\R^d,\gamma_d)=\bigoplus_{m\geq0}\mathscr H_m^{(d)},
\]
where \(\mathscr H_m^{(d)}\) is spanned by the Hermite polynomials of total degree \(m\). If \(J_m^{(d)}\) denotes the orthogonal projection onto this space, then
\begin{equation}\label{eq:OU-chaos-real}
 P_d(t)f=\sum_{m\geq0}e^{-mt}J_m^{(d)}f,\qquad t\geq0,
\end{equation}
with convergence in \(L^2(\R^d,\gamma_d)\) for \(f\in L^2(\R^d,\gamma_d)\). On polynomials the sum is finite, so
\begin{equation}\label{eq:OU-chaos-complex}
 P_d(z)f=\sum_{m\geq0}e^{-mz}J_m^{(d)}f,\qquad z\in\C,
\end{equation}
defines an entire continuation of the real-time action.

For a Banach space \(X\), formula~\eqref{eq:OU-chaos-complex} acts coefficientwise on finite-rank \(X\)-valued polynomials. These are dense in \(L^p(\R^d,\gamma_d;X)\), so a bounded extension, when it exists, is unique; we denote it by \(P_d^X(z)\). When the polynomial action is unbounded, we set \(\|P_d^X(z)\|=\infty\); this convention allows us to discuss complex-time bounds without first assuming analyticity. In particular, the quantity \(\Theta_p(X)\) in \eqref{eq:def-Theta-pX} measures the largest possible sector for bounds uniform in \(d\). As it is defined by a supremum, boundedness on \(\Sigma_{\Theta_p(X)}\) itself is not part of the definition.

Uniformity in dimension can equivalently be expressed on a single Gaussian space. To this end we consider the product measure
\[
 \gamma_\infty=\bigotimes_{j\geq1}\gamma_1
\]
on \(\R^{\N}\). If \(f\) depends on the first \(d\) coordinates, regarding it as a function of the first \(d+1\) does not change its norm. Mehler's formula in dimension \(d+1\) then has an extra Gaussian integral of a function independent of the last variable; this integral contributes a factor one. Thus the finite-dimensional semigroups give the same action on functions regarded in either dimension. Cylindrical polynomials are dense: simple functions depending on finitely many coordinates are dense for the product \(\sigma\)-algebra, and finite-rank polynomials are dense in \(L^p(\R^d,\gamma_d;X)\) for each \(d\geq1\). The real-time contraction bound therefore extends the action to the product space. The semigroup law passes by continuity, and strong continuity at zero follows by approximation from the finite-dimensional semigroups. We denote the resulting semigroup by \(P^X\). We write \(A_{p,X}\) for its positive generator, so that \(P^X(t)=e^{-tA_{p,X}}\).

The same approximation argument constructs a holomorphic semigroup from bounds on the polynomial action, both in fixed dimension and on the countable product. In either case write \(P(z)\) for that action and suppose its norm is at most \(M\) on a sector \(\Sigma_\vartheta\). For each \(z\) it has a unique bounded extension by polynomial density. If polynomials \(g_j\) converge to \(f\), then
\[
 \|P(z)g_j-P(z)f\|\leq M\|g_j-f\|.
\]
Thus \(P(\cdot)f\) is a uniform limit on the sector of holomorphic functions. It is holomorphic there, and the extension is holomorphic in operator norm as well. Indeed, take a closed disc of radius \(\rho\) about \(z_0\) inside the sector. By Cauchy's formula the coefficient of order \(n\) in the Taylor series of \(P(\cdot)f\) is linear in \(f\) and has norm at most \(M\rho^{-n}\|f\|\). The resulting operator series therefore converges in norm to \(P(z)\) for \(|z-z_0|<\rho\).

The identity \(e^{-nz}e^{-nw}=e^{-n(z+w)}\) gives the semigroup law on each Hermite component and hence, by density, on the full space. At the vertex we have
\[
 \|P(z)f-f\|\leq(M+1)\|f-g_j\|+\|P(z)g_j-g_j\|.
\]
The first term can be made arbitrarily small by choosing \(j\) large. For this \(j\) the second tends to zero as \(z\to0\), since the Hermite expansion of \(g_j\) is finite. If a bound is available on every smaller sector, this argument applies on each of them. The extensions agree on their intersections because they agree on polynomials.

On the countable product, a cylindrical polynomial depending on the first \(d\) coordinates has the same norm and the same Hermite expansion as in dimension \(d\). Consequently a uniform finite-dimensional bound is exactly a bound on all cylindrical polynomials. Conversely, a bounded holomorphic extension on the product acts on each such polynomial by \eqref{eq:OU-chaos-complex}, by the identity theorem, and hence gives the same bound in every finite dimension. This proves that \(\Theta_p(X)\) is the angle of bounded analyticity of \(P^X\). When it is positive, the analytic-semigroup correspondence gives
\[
 \omega(A_{p,X})=\frac\pi2-\Theta_p(X),
\]
where \(\omega(A)\) denotes the optimal sectorial angle of \(A\).

For \(X\ne\{0\}\), restriction to scalar multiples of a unit vector gives
\begin{equation}\label{eq:Theta-scalar-upper}
 \Theta_p(X)\leq\theta_p.
\end{equation}
Recall that on the sign cube \(\{-1,1\}^n\) with uniform probability measure the {\em Rade\-macher projection} sends \(f\) to \(\sum_{j=1}^n\varepsilon_j \E(\varepsilon_j f)\), where \(\varepsilon_j\) is the \(j\)-th coordinate sign. By definition, the space \(X\) is {\em \(K\)-convex} if these projections are bounded on the \(X\)-valued \(L^2\)-spaces uniformly in \(n\). Pisier's theorem~\cite{Pisier1982} asserts the equivalence
\begin{equation}\label{eq:Pisier-positive-angle}
 \Theta_p(X)>0\quad\Longleftrightarrow\quad X\text{ is }K\text{-convex}.
\end{equation}
For a nonzero \(K\)-convex Banach space \(X\), we thus have \(0< \Theta_p(X)\leq\theta_p\).

\section{Fixed-dimensional sectoriality}\label{sec:fixed-dimensional-sectoriality}

We first keep the dimension \(d\ge 1\) fixed and allow the Banach space \(X\) to be arbitrary. The argument is based on the complex Mehler kernel. We estimate the integral of its absolute value first in one variable and then in the other. For scalar functions, the resulting estimate at a fixed time, \eqref{eq:exact-Schur-bound}, is the case of equal exponents and standard Gaussian measure in the bound of \cite[Theorem~4.2 and Corollary~4.6]{vanNeervenPortal2018}. The absolute kernel gives the same estimate for \(X\)-valued functions. Taking the supremum over a smaller sector \(\Sigma_\vartheta\) gives the bound in \eqref{eq:dimension-dependent-bound}, with its explicit dependence on \(d\) and \(\vartheta\).

Fix \(1<p<\infty\) and \(d\geq1\). We denote the positive generator on \(L^p(\R^d,\gamma_d;X)\) by \(A_d^X\), so that \(P_d^X(t)=e^{-tA_d^X}\). We shall use the notation
\begin{equation}\label{eq:theta-phi-p}
 M_p:=\Bigl|1-\frac2p\Bigr|,\qquad
 \phi_p:=\frac\pi2-\theta_p=\arcsin M_p.
\end{equation}
The last equality follows from \(\theta_p=\arccos M_p\).

\begin{theorem}[Fixed-dimensional sectoriality]
\label{thm:fixed-dimensional-sectoriality}
Let \(X\) be a complex Banach space, \(1<p<\infty\), and \(d\geq1\). The semigroup \(P_d^X\) extends holomorphically to \(\Sigma_{\theta_p}\), and for every \(0<\vartheta<\theta_p\),
\begin{equation}\label{eq:dimension-dependent-bound}
 \sup_{z\in\Sigma_\vartheta}
 \|P_d^X(z)\|_{\cL(L^p(\R^d,\gamma_d;X))}
 \leq\Bigl(\frac{2}{\cos\vartheta-M_p}\Bigr)^{d/2}.
\end{equation}
If \(X\ne\{0\}\), the optimal sectorial angle of its positive generator is
\begin{equation}\label{eq:exact-fixed-sectorial-angle}
 \omega(A_d^X)=\phi_p.
\end{equation}
\end{theorem}
\begin{proof}
\emph{Step~1. The conjugated Mehler kernel.} We begin by writing the real-time operator as an integral operator on a space with translation-invariant measure. Following \cite{Harris2019}, let
\[
 V(x)=\frac12|x|^2,\qquad
 \dd m_d(x)=(2\pi)^{-d/2}\dd x,\qquad c_p=\frac12-\frac1p.
\]
Multiplication by \(e^{-V/p}\) defines a map
\[
 U_p:L^p(\R^d,\gamma_d;X)\to L^p(\R^d,m_d;X).
\]
This map is an isometry. Indeed, \(\dd\gamma_d=e^{-V}\dd m_d\) gives
\[
 \int_{\R^d}\|e^{-V(x)/p}f(x)\|_X^p\dd m_d(x)
 =\int_{\R^d}\|f(x)\|_X^p\dd\gamma_d(x),
\]
and for every \(g\in L^p(\R^d,m_d;X)\) its inverse is given by \(U_p^{-1}g=e^{V/p}g\).

For \(t>0\), write \(a=e^{-t}\). In Mehler's formula \eqref{eq:Mehler-intro}, let \(u\) denote the Gaussian integration variable and substitute \(y=ax+\sqrt{1-a^2}\,u\). The Jacobian gives the factor \((1-a^2)^{-d/2}\), and \(|u|^2=|y-ax|^2/(1-a^2)\). Thus the kernel of \(P_d(t)\) relative to \(m_d\) is
\[
 (1-a^2)^{-d/2}\exp\Bigl(-\frac{|y-ax|^2}{2(1-a^2)}\Bigr).
\]
Conjugation by \(U_p\) multiplies the kernel by \(e^{-V(x)/p}e^{V(y)/p}\). To put the resulting exponent in a form suitable for complex time, introduce the parameter
\begin{equation}\label{eq:s-parameter}
 s=s_z=\frac{1-e^{-z}}{1+e^{-z}}=\tanh(z/2),
 \qquad \Re z>0.
\end{equation}
For the moment take \(z=t\), so that \(s=(1-a)/(1+a)>0\). Write \(u_+=(x+y)/2\) and \(u_-=(x-y)/2\). Since \(y-ax=(1-a)u_+-(1+a)u_-\), expansion of the square gives
\[
 -\frac{|y-ax|^2}{2(1-a^2)}
 =-sV(u_+)-s^{-1}V(u_-)+u_+\cdot u_-.
\]
Here \(u_+\cdot u_-=(|x|^2-|y|^2)/4=(V(x)-V(y))/2\). Adding the exponent \((V(y)-V(x))/p\) from the conjugation therefore leaves \(c_p(V(x)-V(y))\) as the last term. Finally, \(a=(1-s)/(1+s)\) gives \(1-a^2=4s/(1+s)^2\). We have obtained the kernel
\begin{equation}\label{eq:ksp}
 k_{s,p}(x,y)=\frac{(1+s)^d}{2^d s^{d/2}}
 \exp\Bigl(-sV\bigl(\frac{x+y}{2}\bigr)
           -s^{-1}V\bigl(\frac{x-y}{2}\bigr)+c_p(V(x)-V(y))\Bigr).
\end{equation}

For complex \(z=t+i\tau\), \(t>0\), the real and imaginary parts of \(s_z\) can be read off from
\[
 s_z=\frac{1-e^{-2t}+2ie^{-t}\sin\tau}{1+e^{-2t}+2e^{-t}\cos\tau}
     =\frac{\sinh t+i\sin\tau}{\cosh t+\cos\tau}.
\]
The denominator is positive and \(\sinh t>0\), so \(\Re s_z>0\). Moreover, \(|\sin\tau|\leq|\tau|\) and \(\sinh t\geq t\) imply
\[
 \frac{|\Im s_z|}{\Re s_z}
 =\frac{|\sin\tau|}{\sinh t}\leq\frac{|\tau|}{t}.
\]
Both \(s_z\) and \(z\) lie in the right half-plane. Taking the arctangent gives \(|\arg s_z|\leq|\arg z|\). In particular, \(s_z\in\Sigma_\vartheta\) whenever \(z\in\Sigma_\vartheta\). In \eqref{eq:ksp} we take the branch of \(s^{d/2}\) which is holomorphic on the right half-plane and positive for \(s>0\). For each \(x,y\in\R^d\) the kernel \(k_{s_z,p}(x,y)\) is then holomorphic in \(z\).

For \(z\in\Sigma_{\theta_p}\) let \(T_z\) be the integral operator with this kernel, initially acting on compactly supported simple functions. Our aim is to prove its boundedness and to identify it by
\begin{equation}\label{eq:conjugated-kernel}
 (U_p P_d^X(z)U_p^{-1}g)(x)
 =T_zg(x)=\int_{\R^d}k_{s_z,p}(x,y)g(y)\dd m_d(y).
\end{equation}

\smallskip\noindent \emph{Step~2. Integration of the absolute kernel.} Fix \(0<\vartheta<\theta_p\) and \(z\in\Sigma_\vartheta\), and write \(s=s_z=re^{i\alpha}\) and \(\eta=\cos\alpha\). Taking the absolute value in \eqref{eq:ksp} replaces its exponent by its real part. The real part equals
\[
 -\frac18(\Re s)|x+y|^2-\frac18(\Re s^{-1})|x-y|^2
       +\frac12 c_p(|x|^2-|y|^2).
\]
Expanding \(|x\pm y|^2=|x|^2+|y|^2\pm2x\cdot y\), we see that \(\Re(s+s^{-1})\) multiplies the sum of the squares and \(\Re(s-s^{-1})\) multiplies the cross term after \(-1/8\) is factored out. Thus, with
\[
 a_\pm=\Re(s+s^{-1})\pm4c_p,\qquad b=\Re(s-s^{-1}),
\]
we obtain
\begin{equation}\label{eq:absolute-kernel}
 |k_{s,p}(x,y)|
 =\frac{|1+s|^d}{2^d |s|^{d/2}}
  \exp\Bigl(-\frac{a_-|x|^2+a_+|y|^2+2b\,x\cdot y}{8}\Bigr).
\end{equation}

The condition on the angle ensures that the quadratic form in this exponent is positive definite. Indeed, \(\Re(s\pm s^{-1})=\eta(r\pm r^{-1})\) and \(4|c_p|=2M_p\). Since \(r+r^{-1}\geq2\) and \(\eta\geq\cos\vartheta>\cos\theta_p=M_p\), we have \(a_\pm\geq2(\eta-M_p)>0\). For the determinant we find
\begin{equation}\label{eq:quadratic-discriminant}
 a_+a_--b^2=\eta^2\bigl((r+r^{-1})^2-(r-r^{-1})^2\bigr)-16c_p^2
 =4(\eta^2-M_p^2)>0.
\end{equation}
In particular the coefficient \(a_--b^2/a_+\) is positive. Completing the square in \(y\) now gives
\[
 a_-|x|^2+a_+|y|^2+2b\,x\cdot y
 =a_+\bigl|y+(b/a_+)x\bigr|^2+(a_--b^2/a_+)|x|^2.
\]
To integrate \eqref{eq:absolute-kernel} in \(y\), we translate by \((b/a_+)x\) and rescale by \(\sqrt{a_+}/2\). The resulting Gaussian has integral one, since \(\int_{\R^d} e^{-|u|^2/2}\dd m_d(u)=1\). The change of variables contributes \((4/a_+)^{d/2}\), and hence
\[
 \int_{\R^d}|k_{s,p}(x,y)|\dd m_d(y)
 =\frac{|1+s|^d}{(|s|a_+)^{d/2}}
   \exp\Bigl(-\frac{a_--b^2/a_+}{8}|x|^2\Bigr).
\]
The supremum is attained at \(x=0\). Interchanging \(x\) and \(y\) in the completed square interchanges \(a_+\) and \(a_-\). The remaining exponential is then \(\exp(-(a_+-b^2/a_-)|y|^2/8)\), with maximum one at \(y=0\). We have therefore proved the two identities
\begin{align}
 R_s:=\sup_{x\in\R^d}\int_{\R^d}|k_{s,p}(x,y)|\dd m_d(y)
 &=\frac{|1+s|^d}{(|s|a_+)^{d/2}},\label{eq:row-bound-exact}\\
 C_s:=\sup_{y\in\R^d}\int_{\R^d}|k_{s,p}(x,y)|\dd m_d(x)
 &=\frac{|1+s|^d}{(|s|a_-)^{d/2}}.\label{eq:column-bound-exact}
\end{align}

\smallskip\noindent \emph{Step~3. The operator bound on a smaller sector.} Take \(g\in L^p(\R^d,m_d;X)\), and write \(K(x,y)=|k_{s,p}(x,y)|\), \(u(y)=\|g(y)\|_X\), and \(p'=p/(p-1)\). By Fubini's theorem and the column bound,
\begin{align*}
 \int_{\R^d}\!\int_{\R^d}K(x,y)u(y)^p\dd m_d(y)\dd m_d(x)
 &=\int_{\R^d}u(y)^p\Bigl(\int_{\R^d}K(x,y)\dd m_d(x)\Bigr)\dd m_d(y)\\
 &\leq C_s\|g\|_{L^p(\R^d,m_d;X)}^p.
\end{align*}
In particular the inner integral on the left is finite for almost every \(x\). For each such \(x\), H\"older's inequality for the measure \(K(x,y)\dd m_d(y)\) gives
\[
 \Bigl(\int_{\R^d}K(x,y)u(y)\dd m_d(y)\Bigr)^p
 \leq R_s^{p-1}\int_{\R^d}K(x,y)u(y)^p\dd m_d(y).
\]
The kernel integral defining \(T_zg(x)\) therefore converges absolutely. By the triangle inequality for the Bochner integral, its norm to the \(p\)-th power is bounded by the left-hand side. Integrating in \(x\) and using the preceding double integral gives \(\|T_zg\|^p\leq R_s^{p-1}C_s\|g\|^p\). This defines the bounded extension of \(T_z\) from the compactly supported simple functions. Taking \(p\)-th roots and substituting \eqref{eq:row-bound-exact} and \eqref{eq:column-bound-exact}, we obtain
\begin{equation}\label{eq:exact-Schur-bound}
 \|T_z\|\leq R_s^{1/p'}C_s^{1/p}
 =\Bigl(\frac{|1+s|^2}{r\,a_+^{1/p'}a_-^{1/p}}\Bigr)^{d/2}.
\end{equation}

To make the dependence on \(z\) disappear from this estimate, observe that \(2M_p\leq M_p(r+r^{-1})\). Consequently,
\[
 a_\pm\geq\eta(r+r^{-1})-2M_p
 \geq(\cos\vartheta-M_p)(r+r^{-1}).
\]
Since \(1/p'+1/p=1\), the weighted product \(a_+^{1/p'}a_-^{1/p}\) has the same lower bound. On multiplying by \(r\) we find that the denominator in \eqref{eq:exact-Schur-bound} is at least \((\cos\vartheta-M_p)(1+r^2)\). For the numerator we have \(|1+s|^2\leq(1+r)^2\leq2(1+r^2)\). Cancelling \(1+r^2\) gives the bound on the right-hand side of \eqref{eq:dimension-dependent-bound}, uniformly for \(z\in\Sigma_\vartheta\).

\smallskip\noindent \emph{Step~4. Holomorphy and optimality of the angle.} We first determine the action of \(T_z\) on \(U_p h\), where \(h\) is a scalar Hermite polynomial of total degree \(n\). For fixed \(x\in\R^d\), consider
\[
 z\mapsto
 \int_{\R^d} k_{s_z,p}(x,y)e^{-V(y)/p}h(y)\dd m_d(y).
\]
This function is holomorphic on \(\Sigma_{\theta_p}\). To see this, fix a compact subset of that sector. The quadratic form in \eqref{eq:absolute-kernel} is positive definite for each of these times, so the exponential in the absolute kernel is at most one. The prefactor in \eqref{eq:absolute-kernel} is continuous in \(z\) and hence is bounded on the compact set. The integrand is therefore dominated there by a constant times \(e^{-|y|^2/(2p)}|h(y)|\), which is integrable since \(h\) is a polynomial. Dominated convergence gives continuity in \(z\), and Fubini's theorem allows us to interchange the \(y\)-integral with the contour integral along the boundary of any triangle contained in the sector. For each \(x,y\) the integral around the triangle vanishes by Cauchy's theorem. Morera's theorem now gives the asserted holomorphy.

For real \(t>0\) the kernel formula from Step~1 and the identity \(P_d(t)h=e^{-nt}h\) give
\[
 T_t(U_p h)(x)=e^{-nt}(U_p h)(x).
\]
The identity theorem extends this equality to every \(z\in\Sigma_{\theta_p}\), with \(e^{-nz}\) in place of \(e^{-nt}\). For \(x_0\in X\), the scalar kernel allows the constant vector \(x_0\) to be taken outside the integral, so \(U_p^{-1}T_zU_p(h\otimes x_0)=e^{-nz}h\otimes x_0\). By linearity, \(U_p^{-1}T_zU_p\) therefore agrees with the action in \eqref{eq:OU-chaos-complex} on every finite-rank \(X\)-valued polynomial. Such polynomials are dense in \(L^p(\R^d,\gamma_d;X)\), so this proves \eqref{eq:conjugated-kernel}. Since \(U_p\) is an isometry, the estimate for \(T_z\) from Step~3 gives \eqref{eq:dimension-dependent-bound}.

We may now apply the polynomial approximation argument of Section~\ref{sec:prelim} on every \(\Sigma_\vartheta\) with \(\vartheta<\theta_p\). It gives a holomorphic semigroup on their union \(\Sigma_{\theta_p}\) and strong continuity at zero on each smaller sector. If \(X\ne\{0\}\), restriction to scalar multiples of a unit vector, as in the introduction, gives the scalar upper bound \(\theta_p\) in every fixed dimension. Thus \(\theta_p\) is optimal. The corresponding sectorial angle of \(A_d^X\) is its complement \(\pi/2-\theta_p=\phi_p\).
\end{proof}

In \eqref{eq:dimension-dependent-bound} the denominator tends to zero as \(\vartheta\uparrow\theta_p\). To decide whether the semigroup is bounded on the full sector, we return to the estimate at a single complex time.

\begin{corollary}[Boundedness on the full sector]\label{cor:fixed-full-sector}
Fix \(d\ge1\) and let \(X\) be a complex Banach space.
\begin{enumerate}[\rm(1)]
\item\label{it:fixed-full-sector1} If \(1<p<\infty\) and \(p\ne2\), there is a constant \(C_p\), depending only on \(p\), such that
\[
 \sup_{z\in\Sigma_{\theta_p}}\|P_d^X(z)\|_{\cL(L^p(\R^d,\gamma_d;X))}
 \le C_p^{\,d/2}.
\]
\item\label{it:fixed-full-sector2} If \(p=2\), the semigroup \(P_d^X\) is uniformly bounded on the right half-plane if and only if \(X\) is isomorphic to a Hilbert space. In this case a bound depending only on \(X\) holds in every dimension.
\end{enumerate}
\end{corollary}

\begin{proof}
\ref{it:fixed-full-sector1}: \  Suppose that \(p\ne2\), so \(0<M_p=\cos\theta_p<1\). We use the notation of the preceding proof. The two factors in the denominator of \eqref{eq:exact-Schur-bound} are determined by
\[
 r a_\pm=\eta(1+r^2)\pm4c_p r,\qquad
 r=|s_z|,\quad \eta=\cos(\arg s_z).
\]
We show that both factors are bounded away from zero for all nonzero \(z\) with \(|\arg z|\le\theta_p\). Every such \(z=t+i\tau\) has \(t>0\). For \(\tau\ne0\), Step~1 of the preceding proof gives
\[
 |\tan(\arg s_z)|=\frac{|\sin\tau|}{\sinh t}
 <\frac{|\tau|}{t}\le\tan\theta_p .
\]
Thus \(\eta>M_p\), also when \(\tau=0\), since then \(\eta=1\). As \(4|c_p|=2M_p\), it follows that \(r a_\pm\ge (\eta-M_p)(1+r^2)+M_p(1-r)^2>0\).

As \(z\to0\), \(s_z=\tanh(z/2)\to0\). Since \(\eta\ge M_p\), we obtain \(\liminf_{z\to0} r a_\pm\ge M_p\). At the other end of the sector, \(\Re z\ge M_p|z|\) gives \(e^{-z}\to0\) as \(|z|\to\infty\). Hence \(s_z\to1\), and \(r a_\pm\to 2\pm4c_p\), both limits being positive since \(M_p<1\). On the compact part of the closed sector between a small and a large circle the two factors are continuous and strictly positive. Together these observations give a common lower bound \(b_p>0\) on the whole sector. The numerator \(|1+s_z|^2\) is also bounded there, since it tends to one at zero and to four at infinity. Now the denominator in \eqref{eq:exact-Schur-bound} is \((r a_+)^{1/p'}(r a_-)^{1/p}\ge b_p\), because \(1/p'+1/p=1\). Taking \(C_p\) to be the supremum of \(|1+s_z|^2/b_p\) on this sector proves \ref{it:fixed-full-sector1}.

\ref{it:fixed-full-sector2}:\ Suppose first that the half-plane bound holds with constant \(M\) in dimension \(d\). It holds with the same constant in dimension one. Indeed, a function of the first Gaussian coordinate has the same norm in both dimensions, and the two semigroups agree on such functions by \eqref{eq:OU-chaos-complex} and density.

In dimension one consider \(z=t+i\pi/2\) as \(t\downarrow0\). Then \(s_z\to i\). Since \(c_2=0\), the kernel in \eqref{eq:ksp} has the pointwise limit
\[
 \frac{1+i}{2\sqrt{i}}\exp\Bigl(-\frac{i(x+y)^2}{8}
                              +\frac{i(x-y)^2}{8}\Bigr)
 =2^{-1/2}e^{-ixy/2}.
\]
For a compactly supported simple function \(g:\R\to X\), we use the Fourier transform
\[
 \widehat g(\xi)=\int_{\R}e^{-iy\xi}g(y)\dd m_1(y),
 \qquad \dd m_1(y)=(2\pi)^{-1/2}\dd y.
\]
For fixed \(x\), the kernels are uniformly bounded on the support of \(g\) for all sufficiently small \(t\), by continuity of \eqref{eq:ksp} at \(s=i\). The dominated convergence theorem therefore gives
\[T_{t+i\pi/2}g(x)\to 2^{-1/2}\widehat g(x/2).\]
By \eqref{eq:conjugated-kernel}, each \(T_{t+i\pi/2}\) has norm at most \(M\) on \(L^2(\R,m_1;X)\). Fatou's lemma gives the same bound for the limit. The dilation \(h\mapsto 2^{-1/2}h(\cdot/2)\) is an isometry on this space. We conclude that
\[\|\widehat g\|_{L^2(\R,m_1;X)}\le M\|g\|_{L^2(\R,m_1;X)}.\]
By density the Fourier transform extends boundedly to \(L^2(\R;X)\), since \(m_1\) is a constant multiple of Lebesgue measure. Kwapie\'n's characterisation~\cite{Kwapien1972} (see also \cite[Theorem~2.1.18]{HNVW1}) implies that \(X\) is isomorphic to a Hilbert space.

Conversely, for a Hilbert space \(H\) the Hermite components are orthogonal in \(L^2(\R^d,\gamma_d;H)\). Each is multiplied by \(e^{-nz}\) with \(|e^{-nz}|\le1\) when \(\Re z>0\), so \(P_d^H(z)\) is a contraction. An isomorphism \(S:X\to H\) commutes with these multipliers on polynomial coefficients. It follows by density that
\[\|P_d^X(z)\|\le\|S\|\,\|S^{-1}\|\]
throughout the half-plane and in every dimension.

In both parts, whenever the full-sector bound holds, it also holds on the boundary rays. Indeed, \(z\mapsto P_d(z)F\) is continuous on \(\C\) for each finite-rank polynomial \(F\) by \eqref{eq:OU-chaos-complex}. The same norm inequality therefore holds at a boundary time by passage to the limit, and polynomial density gives the bounded extension there.\qedhere
\end{proof}

The dependence on \(X\) in Corollary~\ref{cor:fixed-full-sector}\ref{it:fixed-full-sector2} can already be seen in dimension one. For \(X=\ell_N^1\) the best half-plane bound is \(\sqrt N\). Indeed, taking for \(S\) the identity from \(\ell_N^1\) to \(\ell_N^2\) gives the upper bound, since \(\|a\|_2\le\|a\|_1\le\sqrt N\,\|a\|_2\). For the lower bound, let \(h=\mathbf 1_{[0,1)}\) and let \(g\) have coordinates
\[g_j(y)=h(y-j),\qquad  (1\le j\le N).\]
The supports are disjoint intervals of length one, so \(\|g\|_{L^2(\R;\ell_N^1)}=\sqrt N\). Translation gives \(\widehat g_j(\xi)=e^{-ij\xi}\widehat h(\xi)\). Thus \(\|\widehat g(\xi)\|_1=N|\widehat h(\xi)|\), and Plancherel's theorem gives
\[\|\widehat g\|_{L^2(\R;\ell_N^1)}=N\|h\|_{L^2(\R)}=N.\]
The proof of part~\ref{it:fixed-full-sector2} showed that any half-plane bound \(M\) also bounds the Fourier transform on \(L^2(\R;X)\). Applying this to \(g\) gives \(N\le M\sqrt N\), as claimed.

\section{The exact mixed-norm angle}\label{sec:mixed-optimal}

We now turn to estimates uniform in Gaussian dimension. For \(1<p,q<\infty\), the optimal angle for \(L^q(0,1)\) is the smaller of the two scalar angles associated with the outer and inner exponents: put
\begin{equation}\label{eq:theta-pq}
 \theta_{p,q}:=\min\{\theta_p,\theta_q\}.
\end{equation}
Our aim is to prove contractivity throughout \(\Sigma_{\theta_{p,q}}\) and to exclude dimension-free boundedness on any larger sector. Both parts of the argument come from the same inequality for the mixed duality map. Its sectorial bound gives contractivity through the symmetry of the Mehler coupling, while its extremal directions produce strict norm increases that can be amplified by tensor products.

\subsection{The mixed duality map}

We begin with functions taking values in \(\ell_m^q\), keeping all estimates independent of \(m\). To express sectorial bounds for the duality pairing, write
\begin{equation}\label{eq:chi-r}
 \chi_r:=\frac{|r-2|}{2\sqrt{r-1}}=\cot\theta_r,
 \qquad 1<r<\infty,
\end{equation}
so that
\begin{equation}\label{eq:chi-pq}
 \chi_{p,q}:=\max\{\chi_p,\chi_q\}=\cot\theta_{p,q}.
\end{equation}
The appropriate duality map combines the \(\ell^q\)-norm with the outer exponent \(p\). We use the sesquilinear pairing \(\langle\xi,\eta\rangle=\sum_{k=1}^m\xi_k\overline{\eta_k}\) between \(\ell_m^q\) and \(\ell_m^{q'}\), linear in its first argument, and set
\begin{equation}\label{eq:Jpq-def}
 J_{p,q}(\xi):=\|\xi\|_q^{p-q}
       (|\xi_k|^{q-2}\xi_k)_{k=1}^m,\qquad J_{p,q}(0):=0.
\end{equation}
Here \(|\xi_k|^{q-2}\xi_k\) is zero when \(\xi_k=0\). Then
\begin{equation}\label{eq:Jpq-identities}
 \langle\xi,J_{p,q}(\xi)\rangle=\|\xi\|_q^p,
 \qquad \|J_{p,q}(\xi)\|_{q'}=\|\xi\|_q^{p-1},
\end{equation}
and the real derivative of \(\|\xi\|_q^p\) in direction \(h\) is \(p\Re\langle h,J_{p,q}(\xi)\rangle\). Integration of this identity gives the corresponding derivative of the mixed norm to the \(p\)-th power. The following inequality controls the imaginary part of the two-point pairing by its real part. He uses this inequality \cite[Lemma~2.4]{He2026} together with Haase's two-point reduction \cite[Theorem~2.2]{Haase2016} to obtain contractivity for general symmetric contraction semigroups. We give the calculation because we need its equality directions as well as the bound.

\begin{lemma}[Sectorial monotonicity]\label{lem:mixed-sectorial-duality-map}
Let \(1<p,q<\infty\) and \(m\geq1\). For \(a,b\in\ell_m^q\), put \(W=\langle a-b,J_{p,q}(a)-J_{p,q}(b)\rangle\). Then
\begin{equation}\label{eq:mixed-sectorial-monotonicity}
 \Re W\geq0,\qquad |\Im W|\leq\chi_{p,q}\Re W.
\end{equation}
For every \(m\geq2\), the constant \(\chi_{p,q}\) is optimal. Infinitesimally, the contribution \(\chi_p\) is already attained in dimension one, and the contribution \(\chi_q\) in dimension two.
\end{lemma}
\begin{proof}
We first prove a differential version of the inequality and then integrate it along the segment from \(b\) to \(a\). Suppose that \(u\) has no zero coordinates. By homogeneity we may assume \(\|u\|_q=1\). For a direction \(h\), write \(h_k=u_k(\alpha_k+i\beta_k)\), with \(\alpha_k,\beta_k\in\R\). The numbers \(|u_k|^q\) are probability weights; we write \(\E_u\alpha=\sum_k|u_k|^q\alpha_k\), and use \(\operatorname{Var}_u\) and \(\operatorname{Cov}_u\) for the corresponding variance and covariance. At a nonzero coordinate one has
\[
 \left.\frac{\dd}{\dd t}\right|_{t=0}|u_k+t h_k|^a
 =a|u_k|^a\alpha_k\qquad (a\in\R).
\]
In particular the derivative of \(\|u+t h\|_q\) at zero, under our normalisation, is \(\E_u\alpha\). Differentiating the three factors \(\|u\|_q^{p-q}\), \(|u_k|^{q-2}\), and \(u_k\) in \eqref{eq:Jpq-def} gives
\begin{equation}\label{eq:Djpq}
 (DJ_{p,q}(u)h)_k=|u_k|^{q-2}u_k
 \bigl((q-1)\alpha_k+(p-q)\E_u\alpha+i\beta_k\bigr).
\end{equation}
To compute the pairing, multiply \(\alpha_k+i\beta_k\) by \((q-1)\alpha_k+(p-q)\E_u\alpha-i\beta_k\) and average with weights \(|u_k|^q\). The real terms before centring are \((q-1)\E_u\alpha^2+\E_u\beta^2 +(p-q)(\E_u\alpha)^2\). The imaginary terms are \((q-2)\E_u(\alpha\beta)+(p-q)(\E_u\alpha)(\E_u\beta)\). Subtracting the appropriate products of means in each expression gives, for \(Z=\langle h,DJ_{p,q}(u)h\rangle\),
\begin{align}
 \Re Z&=(q-1)\operatorname{Var}_u\alpha
       +\operatorname{Var}_u\beta
       +(p-1)(\E_u\alpha)^2+(\E_u\beta)^2,
       \label{eq:mixed-Hessian-real}\\
 \Im Z&=(q-2)\operatorname{Cov}_u(\alpha,\beta)
       +(p-2)(\E_u\alpha)(\E_u\beta).
       \label{eq:mixed-Hessian-imag}
\end{align}
The mean and fluctuation terms separate in these identities. The mean terms involve \(p\), while the variance and covariance terms involve \(q\). Applying the Cauchy--Schwarz inequality and the elementary inequality \(2ab\leq a^2+b^2\) to each pair gives
\begin{align*}
 |q-2|\,|\operatorname{Cov}_u(\alpha,\beta)|
 &\leq\chi_q\bigl((q-1)\operatorname{Var}_u\alpha
                         +\operatorname{Var}_u\beta\bigr),\\
 |p-2|\,|\E_u\alpha|\,|\E_u\beta|
 &\leq\chi_p\bigl((p-1)(\E_u\alpha)^2+(\E_u\beta)^2\bigr).
\end{align*}
Since \(\Re Z\geq0\), the larger of \(\chi_p\) and \(\chi_q\) controls their sum. For an unnormalised \(u\), put \(r=\|u\|_q\) and apply the computation to \(u/r,h/r\). The identity \(J_{p,q}(r v)=r^{p-1}J_{p,q}(v)\), for \(r>0\), shows that the resulting pairing is multiplied by \(r^p\) when we return to \(u,h\). Thus the ratio and the sign of the real part are unchanged, and we obtain
\begin{equation}\label{eq:mixed-differential-sectorial-monotonicity}
 \Re Z\geq0,\qquad |\Im Z|\leq\chi_{p,q}\Re Z.
\end{equation}

We now pass to finite differences. Set \(h=a-b\) and \(u_t=b+th\), \(0\leq t\leq1\). The only point requiring care is that some coordinates of \(u_t\) may vanish. Identically zero coordinates can be omitted. Away from a zero of the whole vector, the norm factor in \eqref{eq:Jpq-def} is continuously differentiable, and a coordinate zero at \(t_0\) contributes a locally integrable derivative of order \(|t-t_0|^{q-2}\). At a zero of the whole vector, homogeneity gives
\[
 J_{p,q}(u_t)=(t-t_0)|t-t_0|^{p-2}J_{p,q}(h),
\]
which is absolutely continuous since \(p>1\). Thus \(t\mapsto J_{p,q}(u_t)\) is absolutely continuous, and the differential estimate applies except at finitely many points. Consequently,
\begin{equation}\label{eq:mixed-finite-difference-duality}
 W=\int_0^1\langle h,DJ_{p,q}(u_t)h\rangle\dd t.
\end{equation}
The sector in \eqref{eq:mixed-differential-sectorial-monotonicity} is closed and convex, so its integral satisfies \eqref{eq:mixed-sectorial-monotonicity}.

The decomposition into means and fluctuations also identifies the extremal directions. To isolate the \(p\)-contribution, work in dimension one and take
\[
 u_p=1,\qquad h_p=1+i\operatorname{sgn}(p-2)\sqrt{p-1}
 \quad(p\ne2).
\]
Then \(\Re Z=2(p-1)\) and \(\Im Z=|p-2|\sqrt{p-1}\). To isolate the \(q\)-contribution when \(q\ne2\), put \(\sigma=\operatorname{sgn}(q-2)\) and take
\[
 u_q=2^{-1/q}(1,1),\qquad
 h_q=2^{-1/q}(1+i\sigma\sqrt{q-1})(1,-1).
\]
The two coordinates have equal weights, and the ratios of the coordinates of \(h_q\) to those of \(u_q\) are negatives of one another. Hence both means vanish, giving
\[\Re Z=2(q-1),\qquad\Im Z=|q-2|\sqrt{q-1}.\]
The resulting ratios \(|\Im Z|/\Re Z\) are \(\chi_p\) and \(\chi_q\), respectively. These examples embed into every \(\ell_m^q\) with \(m\geq2\). If a smaller constant held for finite differences, applying it to \(a=u+\varepsilon h\), \(b=u\), and letting \(\varepsilon\downarrow0\) would contradict one of these differential identities. If \(p=q=2\), the optimal constant is zero.\qedhere
\end{proof}

\subsection{From the two-point inequality to contractivity}

We next apply the inequality to differences of values of a Gaussian function. The link with the generator is provided by the symmetric coupling underlying Mehler's formula: it expresses the pairing of \(F-P_d(t)F\) with the duality map as an average of two-point pairings. This is a direct Gaussian instance of the general reduction principle in \cite[Theorem~2.4]{Haase2016}.

\begin{proposition}[Rotated accretivity]\label{prop:mixed-rotated-accretivity}
Let \(A\) be the positive Ornstein--Uhlenbeck generator on \(Y=L^p(\R^d,\gamma_d;\ell_m^q)\), where \(1<p,q<\infty\) and \(d,m\geq1\). For \(|\phi|\leq\theta_{p,q}\), the operator \(e^{i\phi}A\) is accretive and
\begin{equation}\label{eq:mixed-rotated-accretivity}
 \Re\int_{\R^d}\langle e^{i\phi}AF(x),J_{p,q}(F(x))\rangle
       \dd\gamma_d(x)\geq0,\qquad F\in\dom(A).
\end{equation}
\end{proposition}
\begin{proof}
For \(t>0\), let \(\nu_t\) be the law of \((g,e^{-t}g+\sqrt{1-e^{-2t}}\,g')\), where \(g,g'\) are independent standard Gaussian vectors in \(\R^d\). The two components are centred Gaussian with covariance \(I_d\) in each component and cross-covariance \(e^{-t}I_d\). Their joint law is therefore invariant under interchange and both marginals equal \(\gamma_d\). For \(F\in Y\), Mehler's formula expresses the pairing with \(F-P_d(t)F\) as an integral of \(\langle F(x)-F(y),J_{p,q}(F(x))\rangle\). Averaging this expression with the one obtained by interchanging \(x\) and \(y\) gives
\begin{align}\label{eq:mixed-Mehler-energy}
 &\int_{\R^d}\langle F-P_d(t)F,J_{p,q}(F)\rangle\dd\gamma_d\notag\\
 &\quad=\frac12\int_{\R^d\times\R^d}\langle F(x)-F(y),
       J_{p,q}(F(x))-J_{p,q}(F(y))\rangle\dd\nu_t(x,y).
\end{align}
All terms are integrable by H\"older's inequality and \eqref{eq:Jpq-identities}, using the two marginals. By Lemma \ref{lem:mixed-sectorial-duality-map}, the integrand has nonnegative real part after multiplication by \(e^{i\phi}\):
\[
 \Re(e^{i\phi}W)\geq
 (\cos\phi-\chi_{p,q}|\sin\phi|)\Re W\geq0.
\]
For \(F\in\dom(A)\), divide \eqref{eq:mixed-Mehler-energy} by \(t\) and use \(t^{-1}(F-P_d(t)F)\to AF\) in \(Y\). This proves \eqref{eq:mixed-rotated-accretivity}. To obtain accretivity in the norm of \(Y\), put \(B=e^{i\phi}A\) and \(J(x)=J_{p,q}(F(x))\). By \eqref{eq:Jpq-identities} we have
\[\int_{\R^d}\langle F(x),J(x)\rangle\dd\gamma_d(x)=\|F\|_Y^p.\] Also
\[\|J(x)\|_{q'}^{p'}=\|F(x)\|_q^{(p-1)p'}=\|F(x)\|_q^p,\]
so \(\|J\|_{L^{p'}(\R^d,\gamma_d;\ell_m^{q'})}=\|F\|_Y^{p-1}\). For \(F\ne0\) and \(\lambda>0\), H\"older's inequality and \eqref{eq:mixed-rotated-accretivity} now give
\[
 \|F+\lambda BF\|_Y\|F\|_Y^{p-1}
 \geq\Re\int_{\R^d}\langle F(x)+\lambda BF(x),J(x)\rangle\dd\gamma_d(x)
 \geq\|F\|_Y^p .
\]
Dividing by \(\|F\|_Y^{p-1}\) gives the accretivity inequality. For \(F=0\) it holds as well.
\end{proof}

For the mixed-norm problem we use the Gaussian realisation
\begin{equation}\label{eq:Xq}
 X_q=L^q(\R^{\N},\gamma_\infty),\qquad 1<q<\infty.
\end{equation}
These spaces are UMD and isometrically isomorphic to \(L^q(0,1)\). In this realisation we may write an \(X_q\)-valued polynomial as \(F(x)(y)\), where \(x\in\R^d\) and \(y\in\R^{\N}\). The semigroup \(P_d(z)\) acts in the variable \(x\). The independent coordinates of \(y\) allow us to form products inside \(X_q\).

We shall use the following observation about the inner \(L^q\)-space. Let \(T\) be a linear map on scalar Gaussian polynomials, in fixed dimension or on the countable product, with polynomial values. Write \(T^Y\) for its coefficientwise action on polynomials with values in \(Y\), and take its norm with respect to the outer Gaussian \(L^p\)-norm. For any measure space \((S,\nu)\) and \(1\leq q<\infty\),
\begin{equation}\label{eq:simple-coefficient-comparison}
 \|T^{L^q(S,\nu)}\|\leq\sup_{m\geq1}\|T^{\ell_m^q}\|,
 \qquad \|T^{X_q}\|=\sup_{m\geq1}\|T^{\ell_m^q}\|\quad(1<q<\infty).
\end{equation}
Indeed, consider a polynomial \(F=\sum_j h_j f_j\) with coefficients \(f_j\in L^q(S,\nu)\). Approximate its finitely many coefficients by simple functions, refining their level sets to a common family of disjoint sets of finite positive measure. The indicators of these sets, each divided by the \(q\)-th root of its measure, span an isometric copy of \(\ell_m^q\), since the \(q\)-th power of the norm of their linear combination is the sum of the \(q\)-th powers of its coefficients. The approximation converges both before and after applying \(T\), since the sums are finite and each scalar function \(h_j\) and \(Th_j\) belongs to the outer \(L^p\)-space. The bound for \(\ell_m^q\) therefore passes to \(F\). For \(X_q\) the reverse inequality follows by taking \(m\) disjoint sets of positive measure in the inner Gaussian space and using the same normalised indicators. These comparisons also hold when one of the norms is infinite.

It remains to estimate the polynomial action on each \(\ell_m^q\). For this we differentiate the norm along a ray in the sector.

\begin{proposition}[Contractivity in the mixed sector]
\label{prop:mixed-sector-contractivity}
Let \(1<p,q<\infty\) and let \((S,\nu)\) be a measure space. For every \(d\geq1\) and \(z\in\Sigma_{\theta_{p,q}}\), the polynomial action \(P_d(z)\) extends to a contraction on \(L^p(\R^d,\gamma_d;L^q(S,\nu))\). These extensions form a holomorphic semigroup on \(\Sigma_{\theta_{p,q}}\). In particular, for \(X_q=L^q(\R^{\N},\gamma_\infty)\),
\begin{equation}\label{eq:mixed-lower-bound}
 \Theta_p(X_q)\geq\theta_{p,q}.
\end{equation}
\end{proposition}
\begin{proof}
Fix \(|\phi|<\theta_{p,q}\), and let \(F=\sum_{n=0}^N F_n\) be an \(\ell_m^q\)-valued polynomial, written as a sum of Hermite components. In \(Y=L^p(\R^d,\gamma_d;\ell_m^q)\) we have \(AF_n=nF_n\). Hence
\[
 G(t):=P_d(te^{i\phi})F=\sum_{n=0}^N e^{-nte^{i\phi}}F_n,
 \qquad G'(t)=-e^{i\phi}AG(t).
\]
The sum is finite, so \(G(t)\) belongs to \(\dom(A)\) for every \(t\). On a compact \(t\)-interval the norms of \(G(t)(x)\) and \(G'(t)(x)\) are bounded by a fixed polynomial in \(|x|\). By \eqref{eq:Jpq-identities} this also gives an integrable bound for the derivative of \(\|G(t)(x)\|_q^p\). The derivative formula following \eqref{eq:Jpq-identities} gives
\[
 \frac{\dd}{\dd t}\|G(t)\|_Y^p
 =-p\Re\int_{\R^d}\langle e^{i\phi}AG(t)(x),J_{p,q}(G(t)(x))\rangle
       \dd\gamma_d(x)\leq0
\]
by Proposition~\ref{prop:mixed-rotated-accretivity}. It follows that \(\|G(t)\|_Y\leq\|G(0)\|_Y=\|F\|_Y\). This holds for every \(m\), so \eqref{eq:simple-coefficient-comparison} gives the same contraction bound for \(L^q(S,\nu)\)-valued polynomials. Polynomial density and the argument of Section~\ref{sec:prelim} give the asserted holomorphic semigroup. Taking \(L^q(S,\nu)=X_q\) gives \eqref{eq:mixed-lower-bound}.
\end{proof}

\subsection{Sharpness and the optimal angle}

We have proved contractivity on \(\Sigma_{\theta_{p,q}}\). The same estimate holds on its boundary rays, since the polynomial action is continuous in \(z\) and finite-rank polynomials are dense. For each angle \(\phi\) with \(\theta_{p,q}<|\phi|<\pi/2\), the extremal directions in Lemma~\ref{lem:mixed-sectorial-duality-map} give an affine polynomial whose norm strictly increases at some time \(z=te^{i\phi}\), \(t>0\). We then take tensor products to raise the resulting norm quotient to its \(d\)-th power at this same time. This rules out a dimension-free bound on every larger sector.

To compute the change in norm of an affine polynomial we shall average a Taylor expansion against a Gaussian measure. Suppose \(b:\R\to\C\) is measurable and \(|b(s)|\leq C(1+|s|^N)\) for all \(s\in\R\) and some \(C,N>0\). Suppose also that \(b(s)=b_0+b_1s+b_2s^2+o(s^2)\) at zero. Then
\begin{equation}\label{eq:Gaussian-Taylor-average}
 \int_{\R}b(ax)\dd\gamma_1(x)=b_0+b_2a^2+o(a^2)\qquad(a\to0).
\end{equation}
Indeed, write the remainder as \(s^2r(s)\), with \(r(0)=0\). The function \(r\) tends to zero at zero and satisfies \(|r(s)|\leq C(1+|s|^N)\) for some \(C,N\): near zero it is bounded, and away from zero the stated growth bound for \(b\) applies. For \(|a|\leq1\), the integrable function \(Cx^2(1+|x|^N)\) thus dominates \(|x^2r(ax)|\). Dominated convergence shows that the integrated remainder is \(o(a^2)\). The linear term integrates to zero, and the quadratic term has integral \(b_2a^2\).

\begin{proposition}[A strict one-dimensional norm gain]
\label{prop:mixed-strict-one-dimensional-gain}
Let \(1<p,q<\infty\) and \(\theta_{p,q}<|\phi|<\pi/2\). There are \(m\in\{1,2\}\), \(u,h\in\ell_m^q\), and \(\varepsilon,t>0\) such that, for \(F_\varepsilon(x)=u+\varepsilon xh\),
\begin{equation}\label{eq:mixed-strict-one-dimensional-gain}
 \|P_1(te^{i\phi})F_\varepsilon\|_{L^p(\R,\gamma_1;\ell_m^q)}
 >\|F_\varepsilon\|_{L^p(\R,\gamma_1;\ell_m^q)}.
\end{equation}
\end{proposition}
\begin{proof}
Conjugation reduces the proof to \(\phi>\theta_{p,q}\). Choose the \(p\)-extremal from Lemma \ref{lem:mixed-sectorial-duality-map} if \(\chi_p>\chi_q\), and the \(q\)-extremal otherwise. For this pair \(u,h\),
\begin{equation}\label{eq:mixed-Z-extremal}
 Z:=\langle h,DJ_{p,q}(u)h\rangle,\qquad
 \Re Z>0,\qquad \Im Z=\chi_{p,q}\Re Z.
\end{equation}
Since \(\chi_{p,q}=\cot\theta_{p,q}\),
\begin{equation}\label{eq:mixed-rotated-Z-negative}
 \Re(e^{i\phi}Z)<0.
\end{equation}
For \(F_\varepsilon(x)=u+\varepsilon xh\), the Hermite expansion gives
\[
 P_1(te^{i\phi})F_\varepsilon
 =u+\varepsilon e^{-te^{i\phi}}xh.
\]
To compute the change of norm along this ray, we put \(Y=L^p(\R,\gamma_1;\ell_m^q)\) and set
\begin{equation}\label{eq:mixed-Iepsilon}
 I_\varepsilon:=\int_{\R}\langle\varepsilon xh,
                    J_{p,q}(u+\varepsilon xh)\rangle\dd\gamma_1(x).
\end{equation}
The derivative formula for the duality map yields
\[
 \left.\frac{\dd}{\dd t}
 \|P_1(te^{i\phi})F_\varepsilon\|_Y^p\right|_{t=0}
 =-p\Re(e^{i\phi}I_\varepsilon).
\]
Differentiation under the Gaussian integral is justified by a bound of the form \(C|x|(1+|x|)^{p-1}\), locally uniform in \(t\). To make this derivative positive, we will use \eqref{eq:mixed-rotated-Z-negative} and the expansion
\begin{equation}\label{eq:mixed-Iepsilon-expansion}
 I_\varepsilon=\varepsilon^2Z+o(\varepsilon^2).
\end{equation}
Indeed, put \(b(s)=\langle sh,J_{p,q}(u+sh)\rangle\) for real \(s\). Every coordinate of \(u\) is nonzero, so \(J_{p,q}\) is differentiable at \(u\). Pairing its first-order expansion with \(sh\) gives
\[
 b(s)=s\langle h,J_{p,q}(u)\rangle+s^2Z+o(s^2).
\]
By \eqref{eq:Jpq-identities} we have \(|b(s)|\leq |s|\,\|h\|_q(\|u\|_q+|s|\,\|h\|_q)^{p-1}\). Formula~\eqref{eq:Gaussian-Taylor-average}, applied with \(a=\varepsilon\), now gives \eqref{eq:mixed-Iepsilon-expansion}. Since \(\Re(e^{i\phi}Z)<0\), it follows that \(\Re(e^{i\phi}I_\varepsilon)<0\) for all sufficiently small \(\varepsilon>0\). The derivative at zero is therefore positive. Fixing such an \(\varepsilon\), we obtain the strict norm increase for all sufficiently small \(t>0\).\qedhere
\end{proof}

We next record how the norm quotient changes when we take products in independent coordinates. The same formula will be used below for the pointwise estimates.

\begin{lemma}[Products in independent coordinates]\label{lem:product-norm}
Let \((S,\nu)\) be a finite measure space and \(F\) a polynomial on \(\R\) with coefficients in \(L^q(S,\nu)\). For \(d\geq1\) set
\[
 G_d(x)(s_1,\ldots,s_d)=\prod_{j=1}^d F(x_j)(s_j).
\]
For every \(z\in\C\),
\begin{equation}\label{eq:product-norm}
 \|P_d(z)G_d\|_{L^p(\R^d,\gamma_d;L^q(S^d,\nu^{\otimes d}))}
 =\|P_1(z)F\|_{L^p(\R,\gamma_1;L^q(S,\nu))}^{d}.
\end{equation}
\end{lemma}
\begin{proof}
A product of one-dimensional Hermite polynomials of degrees \(n_1,\ldots,n_d\) is a Hermite polynomial of total degree \(\sum_j n_j\). Its multiplier at time \(z\) is \(\prod_j e^{-n_jz}\). Expanding each factor of \(G_d\) therefore gives
\[
 (P_d(z)G_d)(x)(s_1,\ldots,s_d)=\prod_{j=1}^d (P_1(z)F)(x_j)(s_j).
\]
For fixed \(x\), integration of the \(q\)-th power of the absolute value over \(S^d\) factors into \(d\) integrals, one for each \(s_j\). Thus the inner norm is \(\prod_j\|(P_1(z)F)(x_j)\|_{L^q(S,\nu)}\). Its \(p\)-th power is again a product, this time of functions of the separate Gaussian coordinates \(x_j\). Integrating over \(\R^d\) and taking the \(p\)-th root proves \eqref{eq:product-norm}. At \(z=0\) the same formula gives the norm of \(G_d\) itself.
\end{proof}

\begin{theorem}[Optimal dimension-free mixed-norm angle]
\label{thm:mixed-optimal-angle}
Let \(1<p,q<\infty\) and \(X_q=L^q(\R^{\N},\gamma_\infty)\). Then
\begin{equation}\label{eq:mixed-optimal-angle}
 \Theta_p(X_q)=\theta_{p,q}=\min\{\theta_p,\theta_q\}.
\end{equation}
More precisely,
\begin{equation}\label{eq:mixed-optimal-contractivity}
 \|P_d^{X_q}(z)\|_{\cL(L^p(\R^d,\gamma_d;X_q))}\leq1,
 \qquad d\geq1,\quad z\in\Sigma_{\theta_{p,q}},
\end{equation}
whereas for every \(\theta_{p,q}<\theta\leq\pi/2\) there are \(z\in\Sigma_\theta\) and \(c>1\) such that
\begin{equation}\label{eq:mixed-exponential-sharpness}
 \|P_d^{X_q}(z)\|\geq c^d,\qquad d\geq1.
\end{equation}
The same conclusions hold with \(X_q=L^q(0,1)\).
\end{theorem}
\begin{proof}
Proposition~\ref{prop:mixed-sector-contractivity} gives \eqref{eq:mixed-optimal-contractivity}. Suppose \(\theta_{p,q}<\theta\leq\pi/2\) and choose \(\theta_{p,q}<\phi<\theta\). Proposition~\ref{prop:mixed-strict-one-dimensional-gain} gives a time \(z=te^{i\phi}\) and an affine \(\ell_m^q\)-valued polynomial \(F\), with \(m=1\) or \(2\), for which the quotient of the norm of \(P_1(z)F\) by that of \(F\) is some \(c>1\). Use Lemma~\ref{lem:product-norm} with counting measure on \(S=\{1,\ldots,m\}\). The polynomial \(G_d\) takes values in \(\ell_{m^d}^q\), and its norm quotient is exactly \(c^d\). The comparison \eqref{eq:simple-coefficient-comparison} therefore gives \eqref{eq:mixed-exponential-sharpness} at this same time in every dimension. This excludes a uniform bound on \(\Sigma_\theta\). If \(p=q=2\), contractivity already holds on the right half-plane. Finally the isometry between \(X_q\) and \(L^q(0,1)\) intertwines the two polynomial actions because it acts only on their coefficients.
\end{proof}

Write \(\phi_{p,q}=\pi/2-\theta_{p,q}\). For the positive generator \(A_{p,q}:=A_{p,X_q}\) on the countable Gaussian product the result takes the following form.

\begin{corollary}[Exact sectorial angle]
\label{cor:mixed-exact-sectorial-angle}
For \(1<p,q<\infty\),
\[
 \omega(A_{p,q})=\phi_{p,q}
 =\max\Bigl\{\arcsin\Bigl|\frac2p-1\Bigr|,
              \arcsin\Bigl|\frac2q-1\Bigr|\Bigr\}.
\]
\end{corollary}
\begin{proof}
By Section~\ref{sec:prelim}, the angle of bounded analyticity on the countable product is \(\Theta_p(X_q)\); the corresponding sectorial angle is its complement. Since both scalar angles are in \((0,\pi/2]\), the complement of their minimum is the maximum of their complements, \(\pi/2-\theta_r=\arcsin|2/r-1|\) for \(r=p,q\). This gives the asserted formula.\qedhere
\end{proof}

For \(\theta_q<|\phi|<\theta_p\), Theorem~\ref{thm:fixed-dimensional-sectoriality} gives boundedness on the ray of argument \(\phi\) in each fixed dimension. The proof of Theorem~\ref{thm:mixed-optimal-angle} exhibits a point on that ray at which the norms grow exponentially with \(d\). In particular, if \(\theta_q<\vartheta<\theta_p\), there is no dimension-free bound on \(\Sigma_\vartheta\), and hence none on \(\Sigma_{\theta_p}\). As UMD spaces are \(K\)-convex, the following corollary answers both questions from the introduction.

\begin{corollary}[Failure of the scalar angle for every $p$]
\label{cor:negative-answer}
For every \(1<p<\infty\), there is a UMD space \(X=L^q(0,1)\) with
\begin{equation}\label{eq:strict-angle-failure}
 0<\Theta_p(X)<\theta_p.
\end{equation}
\end{corollary}
\begin{proof}
Since \(\theta_q\to0\) as \(q\downarrow1\) or \(q\to\infty\), we may choose \(1<q<\infty\) with \(\theta_q<\theta_p\). The space \(L^q(0,1)\) is UMD, and Theorem~\ref{thm:mixed-optimal-angle} gives \(\Theta_p(L^q(0,1))=\theta_q>0\).\qedhere
\end{proof}

\section{Finite representability and sharp geometric bounds}
\label{sec:sharp-geometry}

A comparison at a single time transfers both the angle computed above and the pointwise lower bounds of Section~\ref{sec:forbidden} to other Banach spaces. The essential point is that the distortion of a single embedding enters the estimate only once, regardless of the Gaussian dimension.

Recall that \(\ell^q\) is \emph{crudely finitely representable} in \(X\) with constant \(C\geq1\) if, for every \(m\geq1\), there is a complex-linear isomorphism \(S_m:\ell_m^q\to X\) onto its range such that
\begin{equation}\label{eq:crude-finite-rep}
 \|S_m\|\|S_m^{-1}\|\leq C.
\end{equation}
Here \(S_m^{-1}\) is defined on \(S_m(\ell_m^q)\). If this holds with \(C=1+\varepsilon\) for every \(\varepsilon>0\), we say that \(\ell^q\) is \emph{finitely representable} in \(X\). For the transfer below, a fixed distortion bound is sufficient.

\begin{proposition}[Sharp finite-representability obstruction]
\label{prop:mixed-sharp-finite-rep}
Let \(1<p,q<\infty\). If \(\ell^q\) is crudely finitely representable in \(X\) with constant \(C\), then
\begin{equation}\label{eq:mixed-sharp-finite-rep}
 \Theta_p(X)\leq\min\{\theta_p,\theta_q\}.
\end{equation}
In fact, for every \(d\geq1\) and \(z\in\C\),
\begin{equation}\label{eq:pointwise-comparison}
 \|P_d^{X_q}(z)\|\leq C\|P_d^X(z)\|.
\end{equation}
Consequently, every sector of angle larger than \(\min\{\theta_p,\theta_q\}\) and at most \(\pi/2\) contains a point \(z\) at which \(\|P_d^X(z)\|\geq C^{-1}c^d\) for some \(c>1\) and all \(d\geq1\).
\end{proposition}
\begin{proof}
Let \(G\) be an \(\ell_m^q\)-valued polynomial and take an embedding \(S_m\) as in \eqref{eq:crude-finite-rep}. Multiplication of each Hermite component by \(e^{-nz}\) commutes with applying \(S_m\) to its coefficient. Hence \(S_mP_d(z)G=P_d(z)S_mG\). Taking the Gaussian \(L^p\)-norm gives
\[
 \|P_d(z)G\|\leq\|S_m^{-1}\|\,\|P_d(z)S_mG\|
 \leq\|S_m^{-1}\|\,\|P_d^X(z)\|\,\|S_m\|\,\|G\|.
\]
When \(\|P_d^X(z)\|\) is finite this proves the required comparison for each \(\ell_m^q\). Taking the supremum over \(m\) gives \eqref{eq:pointwise-comparison} by \eqref{eq:simple-coefficient-comparison}. The comparison also holds when the right-hand side is infinite. The exponential lower bound now follows from Theorem~\ref{thm:mixed-optimal-angle}. Taking the supremum over all sectors with a dimension-free bound gives \eqref{eq:mixed-sharp-finite-rep}.
\end{proof}

To apply this principle without specifying embeddings, we recall the type and cotype indices. For a finite sequence \(x_j\in X\), write \(R(x_j)\) for \((\E\|\sum_j\varepsilon_jx_j\|^2)^{1/2}\), where the \(\varepsilon_j\) are independent uniform signs. For \(1\leq r\leq2\), type \(r\) means that \(R(x_j)\) is bounded by a constant times \((\sum_j\|x_j\|^r)^{1/r}\). For \(2\leq s\leq\infty\), cotype \(s\) means that \((\sum_j\|x_j\|^s)^{1/s}\) is bounded by a constant times \(R(x_j)\). In both definitions the constant is independent of the sequence. For \(s=\infty\) the sum norm is replaced by the maximum. The corresponding limiting indices are
\begin{equation}\label{eq:type-cotype-indices}
 p_X:=\sup\{r:X\text{ has type }r\},\qquad
 q_X:=\inf\{s:X\text{ has cotype }s\}.
\end{equation}
For a \(K\)-convex space, \(p_X>1\) and \(q_X<\infty\). These are limiting exponents: \(X\) need not have type \(p_X\) or cotype \(q_X\). Let \(X_{\R}\) denote \(X\) regarded as a real Banach space. Its type and cotype indices are the same as those of \(X\), since the defining inequalities involve the same vectors, norms and real signs. Suppose that \(X\) is infinite-dimensional. By the Maurey--Pisier theorem~\cite[p.~47 and Theorem~2.3]{MaureyPisier1976}, for either \(r=p_X\) or \(r=q_X\), and for all \(m\ge1\) and \(\delta>0\), there is a real-linear embedding \(S:\ell_m^r(\R)\to X_{\R}\) with \(\|S\|\,\|S^{-1}\|\le 1+\delta\). The Hermite multipliers at complex times require a complex-linear comparison. We give it in the proof below.

\begin{theorem}[Sharp type--cotype obstruction]
\label{thm:mixed-type-cotype-sharp}
Let \(X\) be infinite-dimensional and \(K\)-convex. For every \(1<p<\infty\),
\begin{equation}\label{eq:mixed-type-cotype-sharp}
 \Theta_p(X)\leq\min\{\theta_p,\theta_{p_X},\theta_{q_X}\}.
\end{equation}
Equivalently, the positive generator \(A_{p,X}\) on \(L^p(\R^{\N},\gamma_\infty;X)\) satisfies
\[
 \omega(A_{p,X})\geq\arcsin\max\Bigl\{
  \Bigl|\frac2p-1\Bigr|,\frac{2-p_X}{p_X},\frac{q_X-2}{q_X}\Bigr\}.
\]
\end{theorem}
\begin{proof}
Fix \(1<p<\infty\) and let \(r\) be either \(p_X\) or \(q_X\). Both indices belong to \((1,\infty)\). We shall prove the pointwise comparison
\begin{equation}\label{eq:real-endpoint-comparison}
 \|P_d^{X_r}(z)\|\le \pi\,\|P_d^X(z)\|,
 \qquad d\ge1,\quad z\in\C,
\end{equation}
where \(X_r=L^r(\R^{\N},\gamma_\infty)\) and both operator norms use the outer exponent \(p\).

Let \(\Omega=\mathbb T^{\N}\) be the countable product of unit circles with its product Haar probability measure \(\mu\), and set \(Y=L^p(\Omega,\mu;X)\). We first observe that \(\|P_d^Y(z)\|=\|P_d^X(z)\|\). Indeed, for a polynomial \(F\) with coefficients in \(Y\), denote by \(F_\omega\) the \(X\)-valued polynomial obtained by evaluating its coefficients at \(\omega\). For almost every \(\omega\) we have \((P_d(z)F)_\omega=P_d(z)F_\omega\), since the multiplier acts only on the Gaussian variable. If \(\|P_d^X(z)\|\) is finite, Fubini's theorem gives
\[
 \begin{aligned}
 \|P_d(z)F\|_{L^p(\R^d,\gamma_d;Y)}^p
 &=\int_\Omega \|P_d(z)F_\omega\|_{L^p(\R^d,\gamma_d;X)}^p\dd\mu(\omega)\\
 &\le \|P_d^X(z)\|^p\,\|F\|_{L^p(\R^d,\gamma_d;Y)}^p .
 \end{aligned}
\]
Polynomial density gives the upper bound. Polynomials constant in \(\omega\) give the reverse bound, including when \(\|P_d^X(z)\|=\infty\).

We next construct complex copies of \(\ell_m^r\) in \(Y\). Fix \(\delta>0\) and let \(S\) be the real embedding above. With \(x_j=Se_j\) and \(\omega_j\) the \(j\)-th circle coordinate, put
\[
 (Ta)(\omega)=\sum_{j=1}^m a_j\omega_jx_j,
 \qquad a=(a_j)_{j=1}^m\in\ell_m^r(\C).
\]
This defines a complex-linear map. Writing \(a_j\omega_j=u_j+iv_j\) with \(u_j,v_j\) real, we have \((Ta)(\omega)=Su+iSv\). Both \(\|u\|_r\) and \(\|v\|_r\) are at most \(\|a\|_r\), so \(\|Ta\|_Y\le 2\|S\|\,\|a\|_r\).

For the lower bound we may assume that \(a_j\ge0\) for every \(j\), since multiplying each circle coordinate by a fixed scalar of modulus one preserves product Haar measure. Put \(\varepsilon_j=\operatorname{sgn}(\Re\omega_j)\). Conditional on these signs, the mean of \(\omega_j\) is \((2/\pi)\varepsilon_j\). Indeed, independence reduces the calculation to one circle, and the mean on the right semicircle is \(\pi^{-1}\int_{-\pi/2}^{\pi/2}e^{it}\dd t=2/\pi\). The mean on the left semicircle is its negative. Hence
\[
 \E(Ta\mid\varepsilon_1,\ldots,\varepsilon_m)
   =\frac{2}{\pi}\,S\bigl((\varepsilon_j a_j)_{j=1}^m\bigr).
\]
For every choice of signs the vector on the right has norm at least \(2\|a\|_r/(\pi\|S^{-1}\|)\). Conditional expectation is a contraction on \(Y\) by Jensen's inequality, so this is also a lower bound for \(\|Ta\|_Y\). Thus \(T\) has distortion at most \(\pi\|S\|\,\|S^{-1}\|\le\pi(1+\delta)\), uniformly in \(m\).

Proposition~\ref{prop:mixed-sharp-finite-rep} now applies in \(Y\). By \eqref{eq:pointwise-comparison} and the norm identity proved above,
\[\|P_d^{X_r}(z)\|\le\pi(1+\delta)\|P_d^X(z)\|.\]
Letting \(\delta\downarrow0\) gives \eqref{eq:real-endpoint-comparison}. In particular, every sector on which the norms for \(X\) are bounded independently of \(d\) has the same property for \(X_r\). Thus \(\Theta_p(X)\le\Theta_p(X_r)=\min\{\theta_p,\theta_r\}\) by Theorem~\ref{thm:mixed-optimal-angle}. Taking first \(r=p_X\) and then \(r=q_X\) proves \eqref{eq:mixed-type-cotype-sharp}.

The generator formulation follows from \(\omega(A_{p,X})=\pi/2-\Theta_p(X)\), established in Section~\ref{sec:prelim}, and the formula for \(\theta_r\): since \(p_X\le2\le q_X\), the two quantities \(|2/p_X-1|\) and \(|2/q_X-1|\) are \((2-p_X)/p_X\) and \((q_X-2)/q_X\), respectively. The function \(\arcsin\) is increasing on \([0,1]\).
\end{proof}

The three terms in \eqref{eq:mixed-type-cotype-sharp} express the scalar restriction from the outer exponent and the two restrictions imposed by the type and cotype of \(X\). For \(X=L^q(0,1)\), the indices are \(p_X=\min\{q,2\}\) and \(q_X=\max\{q,2\}\), so the bound agrees with the exact angle in Theorem~\ref{thm:mixed-optimal-angle}. For other Banach spaces \(X\) the bound may give less information. For example, if \(p_X=q_X=2\), it gives only the scalar upper bound. Equality of these indices with two does not imply attainment of type two and cotype two, or that \(X\) is isomorphic to a Hilbert space.

\section{The complex-time boundedness region}\label{sec:forbidden}
We now fix \(z\in\C\) and ask whether \(\|P_d^{X_q}(z)\|\) can be bounded independently of \(d\). Two one-dimensional tests will give necessary conditions, one for each exponent. We then prove that these conditions together suffice. For the inner exponent \(q\) we use \(F_b(x)(y)=1+bxy\), where \(b\in\C\) and \(x,y\) are independent standard real Gaussian variables. The semigroup acts on \(x\), so at time \(z\) the coefficient \(b\) becomes \(b e^{-z}\).

\subsection{The one-coordinate calculation}\label{sec:one-coordinate}

\begin{lemma}[One-coordinate expansion]\label{lem:one-coordinate}
Let \(1<p,q<\infty\), let \(w=u+iv\in\C\), and let \(x,y\) be independent standard real Gaussians. For \(a\in\R\), set
\begin{equation}\label{eq:Dpq-def}
 D_{p,q}(a,w):=\E_x\bigl(\E_y|1+a wxy|^q\bigr)^{p/q}.
\end{equation}
As \(a\to0\),
\begin{equation}\label{eq:Dpq-expansion}
 D_{p,q}(a,w)=1+\frac p2\bigl((q-1)u^2+v^2\bigr)a^2+o(a^2).
\end{equation}
\end{lemma}
\begin{proof}
For real \(s\) put \(b(s)=|1+sw|^q\). Since \(|1+sw|^2=1+2us+(u^2+v^2)s^2\), expansion of the \(q/2\)-power at one gives
\[
 b(s)=1+qus+\frac q2\bigl((q-1)u^2+v^2\bigr)s^2+o(s^2).
\]
Indeed, the linear term in the binomial expansion contributes \(\frac q2(u^2+v^2)\) to the quadratic coefficient, and the quadratic term contributes \(\frac12\frac q2(\frac q2-1)(2u)^2\). The function \(b\) has polynomial growth, so \eqref{eq:Gaussian-Taylor-average} gives
\[
 \Phi(s):=\int_{\R}|1+swy|^q\dd\gamma_1(y)
 =1+\frac q2\bigl((q-1)u^2+v^2\bigr)s^2+o(s^2).
\]
Raising to the power \(p/q\) multiplies the quadratic coefficient by \(p/q\), since the derivative of \(t^{p/q}\) at one is \(p/q\). For the remaining integral in \(x\) we apply the same averaging formula to \(h(s)=\Phi(s)^{p/q}\). The required growth bound follows from the triangle inequality in \(L^q(\R,\gamma_1)\), which gives \(h(s)\leq(1+|sw|\,\|y\|_{L^q(\R,\gamma_1)})^p\). Thus \(D_{p,q}(a,w)=\int_{\R}h(ax)\dd\gamma_1(x)\) has the expansion \eqref{eq:Dpq-expansion}.
\end{proof}

For \(1<r<\infty\), introduce the real quadratic form
\[
 Q_r(b)=(r-1)(\Re b)^2+(\Im b)^2,\qquad b\in\C.
\]
We shall need the set of all \(w\in\C\) for which multiplication by \(w\) is contractive with respect to \(Q_r\). This set is
\begin{equation}\label{eq:scalar-mehler-region}
 D_r:=\{w\in\C:1-|w|^2\geq 2\chi_r|\Im w|\},
 \qquad \chi_r=\frac{|r-2|}{2\sqrt{r-1}} .
\end{equation}
Indeed, writing \(2Q_r(b)=r|b|^2+(r-2)\Re(b^2)\), we obtain
\[
 2\bigl(Q_r(b)-Q_r(wb)\bigr)
 =r(1-|w|^2)|b|^2+(r-2)\Re\bigl((1-w^2)b^2\bigr).
\]
By homogeneity it suffices to take \(|b|=1\). As \(b\) runs through the unit circle, so does \(b^2\). The minimum of the right-hand side is therefore \(r(1-|w|^2)-|r-2|\,|1-w^2|\). For this minimum to be nonnegative one must have \(|w|\leq1\). Under this condition we may square the two terms in the comparison. Using
\[
 |1-w^2|^2=(1-|w|^2)^2+4(\Im w)^2,\qquad
 r^2-(r-2)^2=4(r-1),
\]
we obtain precisely the inequality in \eqref{eq:scalar-mehler-region}. We have proved the equivalence
\begin{equation}\label{eq:scalar-quadratic-test}
 w\in D_r\quad\Longleftrightarrow\quad
 Q_r(wb)\leq Q_r(b)\quad\hbox{for all }b\in\C .
\end{equation}
By the scalar complex hypercontractivity theorem of Weissler~\cite{Weissler1979} and Epperson~\cite{Epperson1989}, \(D_r\) is the region of contractivity of the Mehler multiplier on \(L^r(\R^d,\gamma_d)\). This is the equal-exponent case of Janson's formulation \cite[Theorem~1]{JansonComplex1997}. Here the multiplier with parameter \(w\) acts by \(w^n\) on the Hermite polynomials of degree \(n\), so that for \(w=e^{-z}\) it is \(P_d(z)\).

\subsection{The exact region for mixed norms}\label{sec:exact-region}

\begin{theorem}[Complex-time boundedness for mixed norms]
\label{thm:exact-complex-region}
Let \(1<p,q<\infty\), \(z\in\C\), and \(w=e^{-z}\). If \(w\in D_p\cap D_q\), then
\[
 \|P_d^{X_q}(z)\|_{\cL(L^p(\R^d,\gamma_d;X_q))}=1
 \qquad\hbox{for every }d\geq1.
\]
If \(w\notin D_p\cap D_q\), there exists \(c=c(p,q,z)>1\) such that \(\|P_d^{X_q}(z)\|\geq c^d\) for every \(d\geq1\). Both statements hold with \(X_q=L^q(0,1)\).
\end{theorem}

\begin{proof}
\emph{Step 1. Necessity of the two scalar conditions.} Suppose first that \(w\notin D_q\). By \eqref{eq:scalar-quadratic-test} there is a \(b\in\C\) such that \(Q_q(wb)>Q_q(b)\). For real \(a\), consider the polynomial \(F(x)(y)=1+abxy\) of the outer Gaussian variable \(x\), where \(y\) is the first inner Gaussian coordinate. At time \(z\) it becomes \(1+aw bxy\). Lemma~\ref{lem:one-coordinate} gives
\[
 D_{p,q}(a,wb)-D_{p,q}(a,b)
 =\frac p2\bigl(Q_q(wb)-Q_q(b)\bigr)a^2+o(a^2).
\]
Here \(D_{p,q}(a,wb)\) is the \(p\)-th power of the norm of \(P_1(z)F\), and \(D_{p,q}(a,b)\) that of \(F\). For sufficiently small \(a>0\) the norm quotient is therefore some \(c>1\).

If \(w\notin D_p\), choose \(b\) with \(Q_p(wb)>Q_p(b)\) and use \(F(x)=1+abx\), constant in the inner variable. In this case the \(p\)-th power of the norm is the scalar Gaussian integral. The Taylor expansion of \(|1+sb|^p\) at \(s=0\) has linear coefficient \(p\Re b\) and quadratic coefficient \(\frac p2 Q_p(b)\), by the calculation in the proof of Lemma~\ref{lem:one-coordinate}. Formula~\eqref{eq:Gaussian-Taylor-average} integrates out the linear term and preserves the quadratic one. Replacing \(b\) by \(wb\) again gives a strict norm increase for sufficiently small \(a>0\). In either case, fix such an \(a\). By Lemma~\ref{lem:product-norm} the product of \(d\) copies of \(F\) in independent coordinates has norm quotient \(c^d\) at this same time \(z\). Its coefficients depend on at most the first \(d\) inner Gaussian coordinates, so it is an \(X_q\)-valued polynomial. This proves the exponential bound.

\smallskip\noindent \emph{Step 2. A second derivative inequality.} Now suppose that \(w\in D_p\cap D_q\). By \eqref{eq:simple-coefficient-comparison}, it suffices to prove contractivity for polynomials with values in \(\ell_m^q\), for each \(m\geq1\). For this purpose we shall apply \cite[Theorem~13]{IvanisviliKalantzopoulos2025} to the function \(\Phi(v)=\|v\|_q^p\) on \(\C^m\), viewed as a real vector space. Formula~\eqref{eq:mixed-Hessian-real} separates its second derivative into a mean term with exponent \(p\) and a variance term with exponent \(q\). The cited theorem requires control of second derivatives even near zero coordinates. We therefore make the calculation for the smooth approximation
\[
 \Phi_\varepsilon(v)
  =\Big(\sum_{j=1}^m (|v_j|^2+\varepsilon^2)^{q/2}\Big)^{p/q},
 \qquad 0<\varepsilon\leq1 .
\]
We will show that for every \(v,h\in\C^m\),
\begin{equation}\label{eq:lens-directional}
 D^2\Phi_\varepsilon(v)[wh,wh]\leq D^2\Phi_\varepsilon(v)[h,h].
\end{equation}
For fixed \(v,h\), put \(s_j=(|v_j|^2+\varepsilon^2)^{1/2}\) and \(S=\sum_j s_j^q\). Define
\[
 \lambda_j=s_j^q/S,\qquad b_j=\overline{v_j}h_j/s_j^2,\qquad
 \mu=\sum_{j=1}^m\lambda_j b_j .
\]
Let \(S(t)=\sum_j(|v_j+t h_j|^2+\varepsilon^2)^{q/2}\) for real \(t\). The \(j\)-th summand equals \(s_j^q(1+2t\Re b_j+t^2|h_j|^2/s_j^2)^{q/2}\). Differentiating at zero and dividing by \(S=S(0)\) gives
\[
 \frac{S'(0)}{S}=q\Re\mu,\qquad
 \frac{S''(0)}{qS}
 =\sum_j\lambda_j\Big((q-2)(\Re b_j)^2+\frac{|h_j|^2}{s_j^2}\Big).
\]
Since \(\Phi_\varepsilon(v+th)=S(t)^{p/q}\), the chain rule gives
\[
 \frac{D^2\Phi_\varepsilon(v)[h,h]}{p\Phi_\varepsilon(v)}
 =\frac{S''(0)}{qS}+(p-q)(\Re\mu)^2 .
\]
To express this in terms of \(Q_p\) and \(Q_q\), observe that
\[
 Q_q(b_j)=(q-2)(\Re b_j)^2+|b_j|^2,\qquad
 \frac{|h_j|^2}{s_j^2}-|b_j|^2
       =\frac{\varepsilon^2|h_j|^2}{s_j^4}.
\]
As \(\sum_j\lambda_j(b_j-\mu)=0\), expanding the squares gives
\[\sum_j\lambda_j Q_q(b_j)=Q_q(\mu)+\sum_j\lambda_j Q_q(b_j-\mu).\]
Adding \((p-q)(\Re\mu)^2\) to \(Q_q(\mu)\) gives \(Q_p(\mu)\). We have thus obtained the regularised form of \eqref{eq:mixed-Hessian-real},
\begin{equation}\label{eq:complex-lens-hessian}
 \frac{D^2\Phi_\varepsilon(v)[h,h]}{p\Phi_\varepsilon(v)}
 = Q_p(\mu)+\sum_j\lambda_j Q_q(b_j-\mu)
       +\sum_j\lambda_j\frac{\varepsilon^2|h_j|^2}{s_j^4}.
\end{equation}
On replacing \(h\) by \(wh\), the mean becomes \(w\mu\) and each centred term becomes \(w(b_j-\mu)\). The first two terms on the right can only decrease by \eqref{eq:scalar-quadratic-test} with \(r=p\) and \(r=q\), respectively. The last term is multiplied by \(|w|^2\leq1\). This proves \eqref{eq:lens-directional}.

\smallskip\noindent \emph{Step 3. Application of the Gaussian theorem.} In \cite[Theorem~13]{IvanisviliKalantzopoulos2025} we use the identity function \(F(t)=t\), the same Mehler parameter \(w\) in all \(m\) coordinates, and the function
\[
 B_\varepsilon(c)=\Big(\sum_{j=1}^m(c_j^2+\varepsilon^2)^{q/2}\Big)^{p/q},
 \qquad c\in[0,\infty)^m .
\]
Thus \(\Phi_\varepsilon(v)=B_\varepsilon(|v_1|,\ldots,|v_m|)\). Each first partial derivative of \(B_\varepsilon\) is strictly positive when all \(c_j>0\). Indeed, differentiating the \(j\)-th summand gives \(q c_j(c_j^2+\varepsilon^2)^{q/2-1}>0\), and the outer power has positive derivative. For fixed \(\varepsilon>0\) all second derivatives grow at most polynomially. All factors with negative exponents that occur on differentiation are bounded since \(c_j^2+\varepsilon^2\geq\varepsilon^2\) and the sum inside the outer power is at least \(m\varepsilon^q\).

The theorem allows correlated Gaussian vectors with nonsingular joint covariance. We need the same Gaussian vector in each coordinate and shall obtain it by approximation. Let \(G_0,G_1,\ldots,G_m\) be independent standard Gaussian vectors in \(\R^d\). For \(0<\delta<1\) put
\[
 \xi_j=\sqrt{1-\delta}\,G_0+\sqrt{\delta}\,G_j,\qquad 1\leq j\leq m.
\]
Each \(\xi_j\) is standard Gaussian. Their joint covariance is nonsingular because the independent terms contribute \(\delta I_{md}\). The covariance between any two distinct vectors is \((1-\delta)I_d\).

For \(c\in(0,\infty)^m\) and \(h\in\C^m\), put
\[
 H_c(h)=D^2\Phi_\varepsilon(c)[h,h]
             -D^2\Phi_\varepsilon(c)[wh,wh]\geq0 .
\]
At this real vector \(c\), the first and second derivatives of \(|c_j+t h_j|\) at zero are \(\Re h_j\) and \((\Im h_j)^2/c_j\). Applying the chain rule gives
\[
 D^2\Phi_\varepsilon(c)[h,h]
 =\sum_{i,j=1}^m \partial_{ij} B_\varepsilon(c)\Re h_i\Re h_j
   +\sum_{j=1}^m\frac{\partial_j B_\varepsilon(c)}{c_j}(\Im h_j)^2 .
\]
For \(F(t)=t\), condition (2.27) of the cited theorem is the comparison of these two Hessians in which each product involving distinct indices \(i,j\) is weighted by the covariance of \(\xi_i,\xi_j\). To write it out, let \(h^{(1)},\ldots,h^{(d)}\in\C^m\) be the columns of an arbitrary \(m\)-by-\(d\) matrix of directions, and let \(e_j\) be the \(j\)-th coordinate vector in \(\C^m\). For the above covariance the expression required to be nonnegative is
\[
 (1-\delta)\sum_{k=1}^d H_c(h^{(k)})
 +\delta\sum_{k=1}^d\sum_{j=1}^m H_c(h_j^{(k)}e_j).
\]
In fact the diagonal terms occur in both sums, so that their total weight is one. The cross terms occur only in the first sum and have weight \(1-\delta\). Every summand is nonnegative by Step~2. The remaining convexity condition (2.25) holds because \(F''=0\).

For scalar polynomials \(f_1,\ldots,f_m\) on \(\R^d\), write \(g_j=P_d(z)f_j\). The conclusion (2.26) of the cited theorem gives
\[
 \E\Phi_\varepsilon\bigl((g_j(\xi_j))_{j=1}^m\bigr)
 \leq \E\Phi_\varepsilon\bigl((f_j(\xi_j))_{j=1}^m\bigr).
\]
As \(\delta\downarrow0\), each \(\xi_j\) converges almost surely to \(G_0\). As \(\varepsilon\downarrow0\), \(\Phi_\varepsilon\) converges locally uniformly to \(\Phi\). Both limits may be taken under the expectations. Indeed \(\Phi_\varepsilon(v)\leq C_{m,p,q}(1+|v|^p)\) for \(0<\varepsilon\leq1\), by its defining formula, and \(|\xi_j|\leq |G_0|+|G_j|\). All the polynomials in the two expectations are thus bounded by a fixed power of \(1+\sum_{j=0}^m |G_j|\), up to a constant, and Gaussian variables have moments of every order. The dominated convergence theorem gives
\[
 \int_{\R^d}\|(g_j(x))_{j=1}^m\|_q^p\dd\gamma_d(x)
 \leq \int_{\R^d}\|(f_j(x))_{j=1}^m\|_q^p\dd\gamma_d(x).
\]
This proves contractivity on each \(\ell_m^q\)-valued polynomial space. By \eqref{eq:simple-coefficient-comparison} and density, it gives contractivity on \(L^p(\R^d,\gamma_d;X_q)\). Constants are fixed, so the operator norm is one. Finally, the isometry between the two realisations of \(X_q\) commutes with the action on polynomial coefficients, as in Theorem~\ref{thm:mixed-optimal-angle}.
\end{proof}

\subsection{Geometry of the boundedness region}\label{sec:lens-geometry}
Write \(w=u+iv\) and put \(\chi=\chi_{p,q}\). By \eqref{eq:scalar-mehler-region}, membership in \(D_p\cap D_q\) is equivalent to \(u^2+v^2+2\chi|v|\leq1\). Completing the square in \(v\) shows that the region is the intersection of two closed discs,
\[
 u^2+(v+\chi)^2\leq1+\chi^2,\qquad
 u^2+(v-\chi)^2\leq1+\chi^2.
\]
For \(\chi>0\) their boundary circles meet at \(-1\) and \(1\). For \(p=q=2\) we have \(\chi=0\) and the two discs coincide.

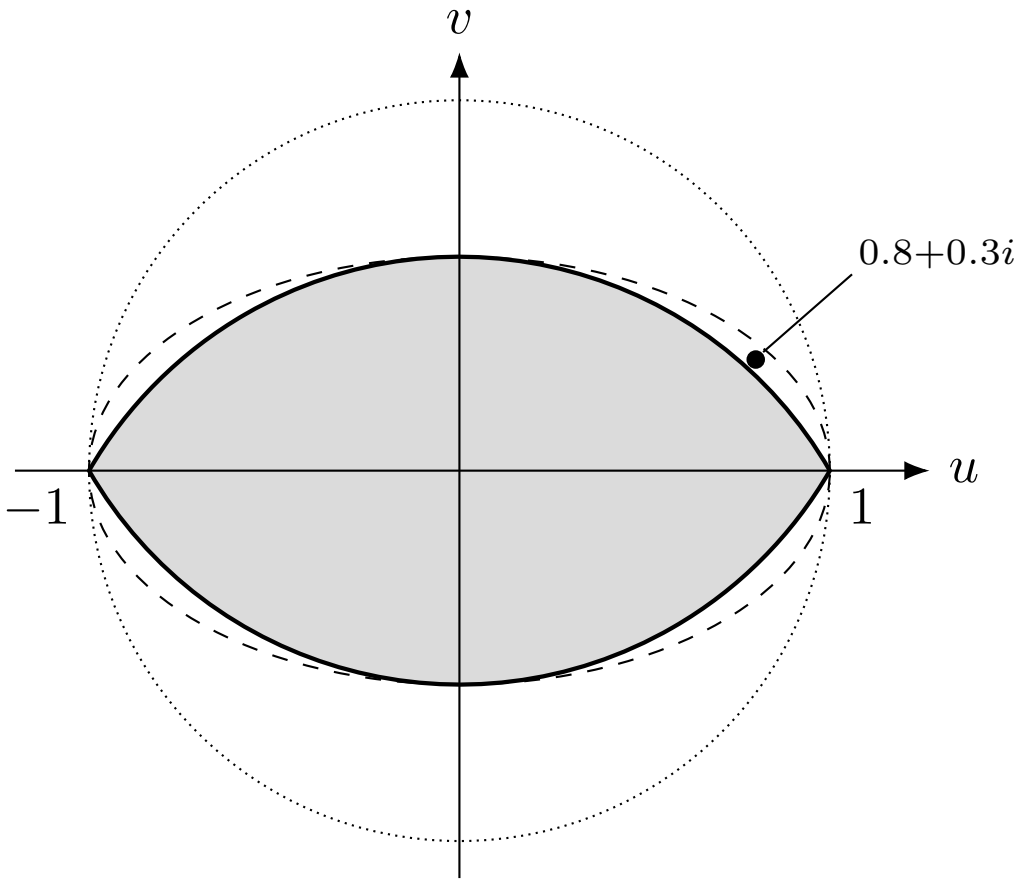
\begin{figure}[!htbp]
\centering
\begin{tikzpicture}[scale=2.45,>=Latex]
 \pgfmathsetmacro{\lensradius}{2/sqrt(3)}
 \fill[black!14] (1,0) arc(30:150:\lensradius)
                      arc(210:330:\lensradius) -- cycle;
 \draw[densely dotted] (0,0) circle[radius=1];
 \draw[dashed] (0,0) ellipse[x radius=1,y radius=.5773503];
 \draw[thick] (1,0) arc(30:150:\lensradius)
                      arc(210:330:\lensradius) -- cycle;
 \draw[->] (-1.20,0)--(1.27,0) node[right] {\(u\)};
 \draw[->] (0,-1.10)--(0,1.13) node[above] {\(v\)};
 \node[below left] at (-1,0) {\(-1\)};
 \node[below right] at (1,0) {\(1\)};
 \fill (.8,.3) circle[radius=.025];
 \draw[thin] (.82,.32)--(1.06,.53)
       node[above right,inner sep=1pt] {\(\scriptstyle 0.8+0.3i\)};
\end{tikzpicture}
\caption{The shaded region is \(D_2\cap D_4=D_4\), including its solid boundary. The dashed ellipse is the necessary condition \(u^2+3v^2\leq1\), and the dotted circle bounds \(D_2\).}
\label{fig:exact-mehler-region}
\end{figure}

Testing \eqref{eq:scalar-quadratic-test} with just \(b=1\) and \(b=i\) gives a weaker condition which will also be used below. For \(w\in D_q\) the first test gives \((q-1)u^2+v^2\leq q-1\), and the second gives \(u^2+(q-1)v^2\leq1\). Together they give
\begin{equation}\label{eq:necessary-ellipse}
 u^2+\kappa_q v^2\leq1,\qquad
 \kappa_q:=\max\{q-1,(q-1)^{-1}\}.
\end{equation}
For example, take \(p=2\), \(q=4\), and \(w=0.8+0.3i\). Then \(u^2+3v^2=0.91<1\), whereas \(1-|w|^2=0.27<0.6/\sqrt3 =2\chi_4|\Im w|\). The point lies strictly inside the ellipse and outside \(D_4\), as shown in Figure~\ref{fig:exact-mehler-region}. Theorem~\ref{thm:exact-complex-region} gives exponential growth at any \(z\) with \(e^{-z}=w\).

In the time plane, write \(z=t+i\tau\). Then \(|e^{-z}|^2=e^{-2t}\) and \(|\Im e^{-z}|=e^{-t}|\sin\tau|\). Multiplying the defining inequality for \(D_p\cap D_q\) by \(e^t/2\) gives
\begin{equation}\label{eq:exact-time-region}
 e^{-z}\in D_p\cap D_q\quad\Longleftrightarrow\quad
 \sinh t\geq\chi_{p,q}|\sin\tau|.
\end{equation}
This recovers the angle of Theorem~\ref{thm:mixed-optimal-angle} directly from the full region. Indeed, if \(z\in\Sigma_{\theta_{p,q}}\) then \(t>0\) and \(\chi_{p,q}|\tau|\leq t\), since \(\chi_{p,q}=\cot\theta_{p,q}\). The inequalities \(|\sin\tau|\leq|\tau|\) and \(t\leq\sinh t\) now give \eqref{eq:exact-time-region}. Conversely, if \(\theta_{p,q}<\alpha<\pi/2\), take \(z=s e^{i\alpha}\). As \(s\downarrow0\) the difference between the two sides of the inequality in \eqref{eq:exact-time-region} is
\[
 s\bigl(\cos\alpha-\chi_{p,q}\sin\alpha\bigr)+O(s^3).
\]
Its linear coefficient is negative, so every larger sector contains points of exponential growth arbitrarily close to zero. If \(p=q=2\), \eqref{eq:exact-time-region} reduces to \(t\geq0\).

\subsection{Transfer to Banach spaces by finite representability}\label{sec:finite-representability}

When \(\ell^q\) is crudely finitely representable in \(X\), the pointwise comparison \eqref{eq:pointwise-comparison} applies directly. To deal also with embeddings into \(X^*\), we need the following duality identity. Its proof uses the canonical bilinear pairing, so the same complex time occurs on the two sides.

\begin{proposition}[Duality]\label{prop:duality}\label{lem:dual-lower-bound}
For a Banach space \(X\), \(1<p<\infty\), and \(z\in\C\),
\begin{equation}\label{eq:dual-lower-bound}
 \|P_d^X(z)\|_{\cL(L^p(\R^d,\gamma_d;X))}
 =\|P_d^{X^*}(z)\|_{\cL(L^{p'}(\R^d,\gamma_d;X^*))},
\end{equation}
with infinity allowed on both sides. In particular,
\begin{equation}\label{eq:duality-norm}
 \|P_d^{X_q}(z)\|_{\cL(L^p(\R^d,\gamma_d;X_q))}
 =\|P_d^{X_{q'}}(z)\|_{\cL(L^{p'}(\R^d,\gamma_d;X_{q'}))}.
\end{equation}
\end{proposition}
\begin{proof} For \(f\in L^p(\R^d,\gamma_d;X)\) and \(g\in L^{p'}(\R^d,\gamma_d;X^*)\) we use the bilinear pairing
\[
 \mathcal B(f,g):=\int_{\R^d}g(x)(f(x))\dd\gamma_d(x).
\]
This pairing is norming in both variables. For a simple \(X\)-valued function, one may select a norming functional on each atom and multiply it by the \((p-1)\)-st power of the norm there, then normalise the resulting function in \(L^{p'}(\R^d,\gamma_d;X^*)\). This recovers the \(L^p(\R^d,\gamma_d;X)\)-norm in the supremum. For a simple \(X^*\)-valued function the same argument uses unit vectors which approximate the norms of its finitely many values, and the \((p'-1)\)-st power for the scalar weights. Simple-function approximation, together with H\"older's inequality, gives both norming properties on the full spaces. Finite-rank polynomials are dense in both spaces. Symmetry of the scalar Hermite projections gives
\[
 \mathcal B(P_d(z)f,g)=\mathcal B(f,P_d(z)g)
\]
for polynomial \(f,g\). Thus a bound for either polynomial action, combined with the norming property, gives the same bound for the other. This proves \eqref{eq:dual-lower-bound}, including the case of infinite norms. The argument only needs the norming pairing, so no identification of the full dual of \(L^p(\R^d,\gamma_d;X)\) is required. Finally, \(X_q^*=X_{q'}\), giving \eqref{eq:duality-norm}.\qedhere
\end{proof}

\begin{corollary}[Finite-representability transfer]\label{cor:finite-rep-transfer}
Let \(1<p,q<\infty\) and suppose that \(\ell^q\) is crudely finitely representable with constant \(C\) in \(X\) or in \(X^*\). If \(e^{-z}\notin D_p\cap D_q\), there is a constant \(c>1\) such that
\[
 \|P_d^X(z)\|\geq C^{-1}c^d,\qquad d\geq1.
\]
\end{corollary}
\begin{proof}
For embeddings into \(X\), Theorem~\ref{thm:exact-complex-region} gives \(\|P_d^{X_q}(z)\|\geq c^d\), and \eqref{eq:pointwise-comparison} bounds the left-hand side by \(C\|P_d^X(z)\|\). If the embeddings take values in \(X^*\), the outer exponent is \(p'\). Since \(\chi_{p'}=\chi_p\), we have \(D_{p'}=D_p\), so the same hypothesis gives the lower bound on \(L^{p'}(\R^d,\gamma_d;X^*)\). By Proposition~\ref{prop:duality} the operator on \(L^p(\R^d,\gamma_d;X)\) has the same norm.
\end{proof}

For an infinite-dimensional \(K\)-convex space, the comparison \eqref{eq:real-endpoint-comparison} gives a necessary condition at each complex time in terms of the two indices of \(X\).

\begin{theorem}[Type--cotype obstruction]
\label{thm:type-cotype-obstruction}
Let \(X\) be infinite-dimensional and \(K\)-convex, let \(1<p<\infty\), and set \(w=e^{-z}\). If the norms \(\|P_d^X(z)\|\) are bounded independently of \(d\), then
\begin{equation}\label{eq:type-cotype-region}
 w\in D_p\cap D_{p_X}\cap D_{q_X}.
\end{equation}
At every \(z\) for which \eqref{eq:type-cotype-region} fails there is a constant \(c>1\) such that
\begin{equation}\label{eq:type-cotype-blowup}
 \|P_d^X(z)\|\ge\pi^{-1}c^d,\qquad d\ge1.
\end{equation}
\end{theorem}
\begin{proof}
If \(w\) lies outside the intersection in \eqref{eq:type-cotype-region}, we can choose \(r\in\{p_X,q_X\}\) such that \(w\notin D_p\cap D_r\). Theorem~\ref{thm:exact-complex-region} for \(X_r\) gives \(c>1\) with \(\|P_d^{X_r}(z)\|\ge c^d\) for every \(d\). By \eqref{eq:real-endpoint-comparison} these norms are at most \(\pi\|P_d^X(z)\|\), which proves \eqref{eq:type-cotype-blowup} and hence the necessary condition.\qedhere
\end{proof}

The ellipse in \eqref{eq:necessary-ellipse} gives a simpler consequence. Set
\begin{equation}\label{eq:kappa-X}
 \kappa_X=\max\{(p_X-1)^{-1},q_X-1\}.
\end{equation}
Since \(1<p_X\le2\le q_X<\infty\), the coefficients \(\kappa_{p_X}\) and \(\kappa_{q_X}\) in \eqref{eq:necessary-ellipse} are \((p_X-1)^{-1}\) and \(q_X-1\), respectively. Thus a point \(w=u+iv\) in both \(D_{p_X}\) and \(D_{q_X}\) must satisfy
\begin{equation}\label{eq:type-cotype-ellipse}
 u^2+\kappa_Xv^2\le1.
\end{equation}
Outside this ellipse \eqref{eq:type-cotype-blowup} holds for every outer exponent \(1<p<\infty\).

\begin{remark}[The full complex-time region]\label{rem:holomorphy-component}
For a nonzero \(K\)-convex space \(X\), let \(\mathscr H_p(X)\) be the connected component containing the positive real axis of
\[
 \bigl\{z\in\C:\sup_{d\geq1}\|P_d^X(z)\|<\infty\bigr\}^{\circ}.
\]
Pisier's theorem ensures that this component is well defined. Restriction to scalar-valued functions places it inside the scalar boundedness region. If \(X\) is infinite-dimensional, Theorem~\ref{thm:type-cotype-obstruction} places the image of \(\mathscr H_p(X)\) under \(z\mapsto e^{-z}\) in \(D_p\cap D_{p_X}\cap D_{q_X}\). In fact the image lies in the interior of this intersection, since \(\mathscr H_p(X)\) is open and the exponential map is open. In particular, \((\Re e^{-z})^2+\kappa_X(\Im e^{-z})^2<1\) on \(\mathscr H_p(X)\), as the interior of the closed ellipse in \eqref{eq:type-cotype-ellipse} is given by the strict inequality.

For \(X=X_q\), Theorem~\ref{thm:exact-complex-region} identifies this component as the open set
\[
 \mathscr H_p(X_q)=
 \{t+i\tau:\sinh t>\chi_{p,q}|\sin\tau|\}.
\]
Indeed, for each fixed \(\tau\), equality in \eqref{eq:exact-time-region} gives precisely the boundary point on that horizontal line, since \(\sinh t\) is strictly increasing. The open set given by the strict inequality is connected. To join any two of its points, move each horizontally to a common real part \(T\) larger than both original real parts and with \(\sinh T>\chi_{p,q}\). The vertical segment at real part \(T\) then lies entirely in the set. Since the set contains the positive real axis, it is the component in the definition of \(\mathscr H_p(X_q)\).

\end{remark}

\section{The calculus angle and its dimension dependence}\label{sec:calculus-cost}

For \(p\ne2\), Garc\'ia-Cuerva, Mauceri, Meda, Sj\"ogren, and Torrea~\cite[Theorems~1 and~2]{GMMST2001} identified \(\phi_p\) as the optimal \(H^\infty\)-calculus angle of the Ornstein--Uhlenbeck generator on \(L^p(\R^d,\gamma_d)\). Carbonaro and Dragi\v{c}evi\'c \cite{CarbonaroDragicevic2017} proved the corresponding upper bound for general symmetric contraction generators on scalar \(L^p\)-spaces. For Gaussian \(L^p\)-spaces with values in an arbitrary UMD space \(X\), \cite[Theorem~1.1]{vanNeervenUMD2026} gives a calculus at some angle smaller than \(\pi/2\), with a bound independent of \(d\). When \(X=X_q\), He's multiplier theorem and the Gaussian sectorial angle determine the optimal angle.

We use \(\omega_{H^\infty}(A)\) for the infimum of angles on which \(A\) has a bounded \(H^\infty\)-calculus. In finite dimension and on the countable Gaussian product, let \(\Pi_0\) denote integration in the Gaussian variable, regarded as the projection onto the constant functions. A symbol on the full space consists of a bounded holomorphic function \(h\) on \(\Sigma_\sigma\) and a scalar \(a\), its prescribed value at zero. The point \(0\) lies outside \(\Sigma_\sigma\), and \(h\) need not have a limit there. We give the pair the norm
\[
 \|(h,a)\|_\sigma=\max\bigl\{\sup_{\lambda\in\Sigma_\sigma}
 |h(\lambda)|,\,|a|\bigr\}.
\]
If \(A_0\) is the restriction of the generator \(A\) to the mean-zero subspace, the full operator is given, whenever the calculus is bounded, by
\[
 (h,a)(A)F=h(A_0)(I-\Pi_0)F+a\Pi_0 F.
\]
Here \(\|\Pi_0\|=1\) and \(\|I-\Pi_0\|\le2\). A bounded calculus on the mean-zero subspace therefore gives a bounded calculus on the full space at the same angle. The converse follows by restriction. The numerical constants below refer to the full space.

\begin{corollary}[Exact calculus angle on the Gaussian product]
\label{cor:exact-OU-calculus-angle}
For \(1<p,q<\infty\), the generator \(A_{p,q}\) on \(L^p(\R^{\N},\gamma_\infty;L^q(\R^{\N},\gamma_\infty))\) satisfies
\[
 \omega_{H^\infty}(A_{p,q})=\omega(A_{p,q})
 =\max\Bigl\{\arcsin\Bigl|1-\frac2p\Bigr|,
             \arcsin\Bigl|1-\frac2q\Bigr|\Bigr\}.
\]
\end{corollary}
\begin{proof}
Fix \(\phi_{p,q}<\sigma<\pi\), where \(\phi_{p,q}=\pi/2-\theta_{p,q}\) is the angle in Corollary~\ref{cor:mixed-exact-sectorial-angle}. The scalar Ornstein--Uhlenbeck semigroup on the countable Gaussian product is symmetric on \(L^2(\R^{\N},\gamma_\infty)\) and contractive on \(L^r(\R^{\N},\gamma_\infty)\) for every \(1\le r\le\infty\). These properties follow from Mehler's formula on cylindrical functions, or directly from its product Markov kernel. He's Theorem~A \cite{He2026} therefore gives an \(H^\infty(\Sigma_\sigma)\)-bound on \(L^p(\R^{\N},\gamma_\infty;\ell_m^q)\) independent of \(m\), with the action first defined by the scalar spectral calculus in each coordinate. At the critical angle \(\phi_{p,q}>0\), He's estimate assumes additional Sobolev regularity of the symbol on the boundary rays. On the larger sector \(\Sigma_\sigma\) considered here, his bound involves the sum of the sector supremum and the absolute value prescribed at zero. This sum is at most twice the norm of the pair defined above. When \(p=q=2\), the Hermite components are mutually orthogonal also for Hilbert space coefficients. The spectral theorem then gives the bound with constant one for every \(0<\sigma<\pi\).

For a bounded holomorphic symbol, the scalar spectral multiplier preserves cylindrical polynomials. It multiplies their Hermite component of degree \(n\) by the value of the symbol at \(n\), with the prescribed value at zero on constants. We may therefore apply \eqref{eq:simple-coefficient-comparison} to this multiplier. He's bound, uniform in \(m\), gives the same bound on the space of \(X_q\)-valued functions by density. For symbols in \(H_0^\infty(\Sigma_\sigma)\), the algebra of bounded holomorphic functions with polynomial decay at zero and infinity, the resulting operator with prescribed value zero agrees with the sectorial calculus of \(A_{p,q}\). Indeed, on a Hermite component of degree \(n\) the generator is multiplication by \(n\), so both calculi act there by evaluation of the symbol at \(n\). Finite sums of these components are dense.

This gives \(\omega_{H^\infty}(A_{p,q})\leq\phi_{p,q}\). The reverse bound follows because an \(H^\infty\)-calculus angle cannot be smaller than the sectorial angle, and Corollary~\ref{cor:mixed-exact-sectorial-angle} identifies that angle as \(\phi_{p,q}\).
\end{proof}

Fix \(1<p,q<\infty\), and let \(A_{p,q,d}\) be the positive Ornstein--Uhlenbeck generator on \(L^p(\R^d,\gamma_d;X_q)\). By Theorem~\ref{thm:fixed-dimensional-sectoriality}, the sectorial angle of each \(A_{p,q,d}\) is \(\phi_p\). We claim that the calculus angle is also \(\phi_p\) for each fixed \(d\). To see this, we use the scalar kernel estimate from Harris's proof of optimal \(R\)-sectoriality~\cite{Harris2019}. Fix \(0<\vartheta<\theta_p\), identify \(X_q\) with \(L^q(0,1)\), and let \(T_z=U_pP_d^{X_q}(z)U_p^{-1}\) as in \eqref{eq:conjugated-kernel}. For \(z\in\Sigma_\vartheta\), Harris bounds the absolute value of the conjugated kernel at \((x,y)\) by a nonnegative radially decreasing Gaussian \(g_z(x-y)\), with \(\sup_{z\in\Sigma_\vartheta}\int_{\R^d}g_z\,\dd m_d<\infty\). This bound may depend on \(d\), \(p\) and \(\vartheta\). Since the level sets of \(g_z\) are balls centred at the origin, integration over these level sets bounds convolution with \(g_z\) by its integral times the centred Hardy--Littlewood maximal operator \(M\) in the Gaussian coordinate, now equipped with the measure \(m_d\). Thus, for almost every \((x,s)\in\R^d\times(0,1)\),
\[
 |T_z F(x,s)|\leq C_{d,p,\vartheta}\,M(|F(\cdot,s)|)(x).
\]

Put \(E=L^p(\R^d,m_d;L^q(0,1))\). For a finite family \(F_j\in E\) and times \(z_j\in\Sigma_\vartheta\), we apply the preceding estimate at time \(z_j\) to \(F_j\). The lattice maximal inequality, applied with the UMD lattice \(L^q((0,1);\ell^2)\)~\cite[Theorem~3.1]{DeleavalKemppainenKriegler2021}, gives
\[
 \Big\|\Big(\sum_j |T_{z_j}F_j|^2\Big)^{1/2}\Big\|_E
 \leq C_{d,p,q,\vartheta}\,
 \Big\|\Big(\sum_j |F_j|^2\Big)^{1/2}\Big\|_E .
\]
By the Khintchine inequalities in the mixed-norm space, each square-function norm is equivalent to the corresponding norm of the randomised sum in \(L^2(\Omega;E)\), where the random signs are independent. This proves \(R\)-boundedness on \(\Sigma_\vartheta\), which carries back to the Gaussian space under the isometry \(U_p\). Since \(\vartheta<\theta_p\) was arbitrary, the semigroup characterisation of \(R\)-sectoriality gives \cite[Proposition~10.3.3]{HNVW2}
\[\omega_R(A_{p,q,d})\leq\pi/2-\theta_p=\phi_p.\]
The operator already admits a bounded calculus by \cite[Theorem~1.1]{vanNeervenUMD2026}. The Kalton--Weis angle comparison on UMD spaces~\cite[Corollary~10.4.10]{HNVW2} therefore gives
\[\omega_{H^\infty}(A_{p,q,d})=\omega_R(A_{p,q,d}).\]
The reverse bound follows from \(\omega(A_{p,q,d})=\phi_p\), proving the claim.

On the countable Gaussian product, however, the sectorial angle is \(\phi_{p,q}\) by Corollary~\ref{cor:mixed-exact-sectorial-angle}. The following estimate quantifies the obstruction to uniform calculus bounds below this latter angle.

\begin{proposition}[Exponential lower bound for the calculus constants]
\label{rem:fixed-dimensional-calculus-bounds}
Fix \(0<\sigma<\phi_{p,q}\), and let \(C_{d,p,q,\sigma}\) be the least constant in the full-space estimate
\[
 \|(h,a)(A_{p,q,d})\|\le C_{d,p,q,\sigma}\,\|(h,a)\|_\sigma,
 \qquad h\in H^\infty(\Sigma_\sigma),\quad a\in\C,
\]
with value infinity if no such calculus exists. There is \(c>1\), independent of \(d\), such that
\[
 2C_{d,p,q,\sigma}\geq c^d-1,\qquad d\geq1.
\]
\end{proposition}
\begin{proof}
Choose \(\theta_{p,q}<\theta<\pi/2-\sigma\). Theorem~\ref{thm:mixed-optimal-angle} gives a single \(z\in\Sigma_\theta\) and \(c>1\) such that \(\|P_d^{X_q}(z)\|\geq c^d\) for all \(d\). At the real time \(1\), the operators are contractions in every dimension. To compare the two times we use the symbol
\[
 f(\lambda)=e^{-z\lambda}-e^{-\lambda}.
\]
At zero the constants cancel, giving \(f(\lambda)=(1-z)\lambda+O(|\lambda|^2)\). For \(\lambda\in\Sigma_\sigma\) we have \(\Re(z\lambda)\geq |z||\lambda|\cos(\theta+\sigma)>0\) and \(\Re\lambda\geq|\lambda|\cos\sigma>0\). Both exponentials therefore decay uniformly at infinity. Thus \(f\in H_0^\infty(\Sigma_\sigma)\) and \(\|f\|_{\infty,\Sigma_\sigma}\leq2\). We give this symbol its continuous value \(f(0)=0\), so \(\|(f,0)\|_\sigma\le2\).

Fix \(d\) for which the calculus bound is finite. Its action on each Hermite component gives, for every finite-rank polynomial \(F\),
\[
 f(A_{p,q,d})F=P_d(z)F-P_d(1)F.
\]
Consequently, the bounded operator \(f(A_{p,q,d})+P_d^{X_q}(1)\) extends the polynomial action at time \(z\). By density, it equals \(P_d^{X_q}(z)\), and
\[
 c^d\leq\|P_d^{X_q}(z)\|
 \leq\|f(A_{p,q,d})\|+\|P_d^{X_q}(1)\|
 \leq2C_{d,p,q,\sigma}+1.
\]
This is the desired estimate. If the calculus does not exist, the bound holds by the convention \(C_{d,p,q,\sigma}=\infty\).\qedhere
\end{proof}

If \(\sigma<\phi_p\), the scalar sectorial angle already rules out such a calculus in every dimension. The additional information concerns the interval \(\phi_p<\sigma<\phi_{p,q}\), which is nonempty precisely when \(\theta_q<\theta_p\). For each \(\sigma\) in this interval the calculus constant is finite in every dimension, and the proposition shows that it grows at least exponentially with \(d\). For example, when \(p=2\) and \(q=4\), the infimal calculus angle is zero in every fixed dimension and \(\pi/6\) on the countable Gaussian product. Conversely, for every \(\sigma>\phi_{p,q}\), the upper-bound argument of Corollary~\ref{cor:exact-OU-calculus-angle} applies in every finite Gaussian dimension. He's bound is independent of the underlying symmetric contraction generator, so it is independent of \(d\). Thus \(\phi_{p,q}\) is also the infimum of angles for a calculus with a bound uniform in \(d\).

\section*{AI disclosure statement}

OpenAI's ChatGPT was used in exploratory mathematical discussions, in checking arguments, in revising the exposition, and in preparing the accompanying Lean~4 formalisation. The ancillary files contain this formalisation of the numbered results of Sections~3--7. The accompanying README identifies the results from the literature that are assumed and specifies where they are used. Responsibility for the mathematical claims and their presentation rests with the author.

The Gaussian angle formula~\eqref{eq:intro-mixed-exact} was obtained for \(p=2\) in the version of this paper dated 11~August~2026 and for all \(1<p<\infty\) in the version dated 2~September~2026. The version of 22~October~2026 contained the sharp inequality for the mixed duality map in Lemma~\ref{lem:mixed-sectorial-duality-map} and examples with coefficients in finite-dimensional \(\ell^q\)-spaces showing sharpness for the Gaussian semigroup.

\end{document}